\documentclass[review]{elsarticle}
\usepackage[top=3cm,bottom=3cm,left=3cm,right=3cm]{geometry}

\usepackage[T1]{fontenc}
\usepackage{lmodern}
\usepackage{amsmath,amssymb,amsthm}
\usepackage{booktabs,array,graphicx}

\usepackage{microtype}
\usepackage{xcolor}
\usepackage[section]{placeins}

\usepackage{tikz}
\usepackage{float}
\usetikzlibrary{decorations.pathreplacing}
\definecolor{veblue}{RGB}{26,91,140}
\definecolor{veorange}{RGB}{177,73,22}
\definecolor{vegreen}{RGB}{20,112,83}
\tikzset{
 vevertex/.style={circle,draw=black,fill=white,inner sep=0pt,minimum size=4pt},
 veselected/.style={vevertex,fill=veorange,draw=veorange},
 veguard/.style={vevertex,fill=veblue,draw=veblue},
 veedge/.style={draw=black,line width=.55pt},
 veprivate/.style={draw=vegreen,line width=1.35pt},
 vejoin/.style={draw=veblue,line width=1pt},
 velabel/.style={font=\scriptsize,inner sep=1pt}
}
\usepackage[hidelinks]{hyperref}
\biboptions{numbers,sort&compress}
\makeatletter
\let\ps@pprintTitle\ps@plain
\makeatother
\newtheorem{theorem}{Theorem}[section]
\newtheorem{lemma}[theorem]{Lemma}
\newtheorem{proposition}[theorem]{Proposition}
\newtheorem{corollary}[theorem]{Corollary}
\newtheorem{conjecture}[theorem]{Conjecture}
\newtheorem{observation}[theorem]{Observation}
\theoremstyle{remark}
\newtheorem{remark}[theorem]{Remark}

\begin{document}

\begin{frontmatter}

\title{Girth Bounds for Well-ve-Covered Graphs\tnoteref{funding}}
\tnotetext[funding]{This work was supported by the Scientific and Technological
Research Council of T\"urkiye (T\"UB\.{I}TAK) under Project No.~126F284.}
\author[gtu]{Yasemin B\"uy\"uk\c{c}olak}
\author[trinity]{Kirsti Kuenzel}
\address[gtu]{Department of Mathematics, Gebze Technical University, Kocaeli, T\"urkiye}
\address[trinity]{Department of Mathematics, Trinity College, Hartford, CT 06106, USA}

\begin{abstract}
A graph is well-ve-covered if all its minimal independent
vertex-edge dominating sets have the same cardinality, and
well-ve-dominated if this holds for all minimal vertex-edge
dominating sets. We prove that a connected well-ve-covered graph
of minimum degree at least two has girth at most nine, with
$C_9$ as the unique {graph with girth equal to nine}. In the bipartite case the
sharp bound is six, attained only by $C_6$. For minimum degree
at least three, the bounds improve to seven in general and four
in the bipartite case. All four conclusions apply particularly
to well-ve-dominated graphs.
{{ For well-ve-covered graphs that are not well-ve-dominated, the general bound
drops from nine to eight, and the bipartite bound drops from six to four. We construct such bipartite well-ve-covered graphs of every minimum degree
at least two in which the common cardinality of the minimal independent
ve-dominating sets is arbitrarily large.}}
Whether girth eight (under minimum degree at least two) and girth seven (under
minimum degree at least three) can occur remains open; we conjecture that
neither does.
\end{abstract}
\end{frontmatter}

\section{Introduction}\label{sec:introduction}
Vertex-edge domination is a variation of classical domination
in which vertices are selected to dominate edges rather than
vertices. Vertex-edge domination was introduced by
Peters~\cite{Peters1986} and subsequently investigated by
Lewis~\cite{Lewis2007}, Lewis et al.~\cite{LewisEtAl2010},
and Boutrig et al.~\cite{BCHH16}.
This concept is equivalent to ordinary isolation in the
framework of Caro and Hansberg~\cite{CH17}.
More recently, Boutrig et al.~\cite{BCM25} introduced
\emph{well-ve-covered graphs}, characterized by the property that
all minimal independent vertex-edge dominating sets have the same
cardinality.
This was followed by the stronger notion of
\emph{well-ve-dominated graphs}, introduced by
B\"uy\"uk\c{c}olak~\cite{Buyukcolak25}, which requires all minimal
vertex-edge dominating sets, without the independence restriction,
to have the same cardinality. By the correspondence to ordinary isolation, they are also called \emph{well-isolated graphs}.
As shown in~\cite{Buyukcolak25}, the class of
well-ve-dominated graphs, {{ or equivalently well-isolated graphs}}, forms a proper subclass of well-ve-covered graphs.

Boutrig et al.~\cite{BCM25} established the co-NP-completeness
of recognizing well-ve-covered graphs and provided a
characterization of well-ve-covered trees.
Orlovich and Shutro~\cite{OS26} strengthened the recognition
hardness result and characterized the unique maximal hereditary
subclass of well-ve-covered graphs.
In a related direction, B\"uy\"uk\c{c}olak~\cite{Buyukcolak25} studied the recognition problem and the maximal hereditary subclass of well-ve-dominated graphs, and showed that well-ve-coveredness and well-ve-domination
coincide for trees. 
{{Boyer et al.~\cite{BGH26}, in their study of the relationships between
domination, isolation, and packing, characterized the trees in which all
maximal packings have the same size and observed that these are exactly the
well-ve-dominated trees.}

{{
A natural step beyond trees is to allow cycles while excluding short
ones. In a well-covered graph~\cite{Plummer70}, all maximal independent
sets have the same size. Finbow et al.~\cite{FHN93} characterized such
graphs of girth at least five. Their characterization implies that
$C_7$ is the only connected well-covered graph of minimum degree at
least two and girth at least six. Equimatchable graphs satisfy the
same condition for maximal matchings. Frendrup et al.~\cite{FHV10}
showed that a connected equimatchable graph of minimum degree at least
two and girth at least five must be $C_5$ or $C_7$. For star factors,
Hartnell and Rall~\cite{HR06} showed that among connected graphs of
minimum degree at least two and girth at least six, only $C_7$ has
all its star factors of the same size.
These results lead us to ask how large the girth of a well-ve-covered
or well-ve-dominated graph of minimum degree at least two can be, and
how the answer changes when the graph is bipartite.
}}

In this work, we investigate how uniformity among minimal
ve-dominating sets, with or without the independence restriction,
constrains girth under minimum-degree and bipartiteness conditions.
The minimum-degree assumption is essential for uniform girth bounds.
Attaching a pendant path of length two to every vertex of an arbitrary
graph preserves its girth and produces a well-ve-covered
graph~\cite{OS26}. In fact, the resulting graph is
also well-ve-dominated. Thus both classes
admit graphs of arbitrarily large girth when leaves are allowed,
motivating our focus on minimum degree at least two.

Our principal results establish girth bounds for well-ve-covered graphs.
{{For minimum degree at least two, the girth is at most nine, with $C_9$ the
only graph attaining equality; for bipartite graphs the sharp bound is six,
attained only by $C_6$. For minimum degree at least three, the
bounds improve to seven and four, respectively.}}
The bipartite
bound {of} four is sharp, whereas sharpness of the general bound
seven remains open. We also show that all four
conclusions hold explicitly for well-ve-dominated graphs.

{{ We call a well-ve-covered graph that is not well-ve-dominated \emph{proper}.
Both extremal cycles $C_6$ and $C_9$ are well-ve-dominated, and hence not proper.
Consequently, a connected proper well-ve-covered graph with minimum degree at
least two has girth at most eight, and girth exactly four if it is bipartite;
for minimum degree at least three the general bound seven is unchanged.}}
We construct bipartite proper {well-ve-covered} examples with arbitrarily
prescribed minimum degree at least two and show that their
common cardinality of minimal independent ve-dominating sets
can grow arbitrarily large, even when the minimum degree is fixed.
Since the class of well-ve-covered graphs is the disjoint union
of well-ve-dominated and proper well-ve-covered graphs,
we summarize the girth bounds for these two subclasses
in Table~\ref{tab:bounds}. 

\begin{table}[htb]
\centering
\caption{Girth bounds and sharpness examples for connected
well-ve-covered graphs.}
\label{tab:bounds}
\small
\setlength{\tabcolsep}{7pt}
\renewcommand{\arraystretch}{1.25}
\begin{tabular*}{\linewidth}{@{\extracolsep{\fill}}lcccc@{}}
\toprule
&
\multicolumn{4}{c}{\textbf{Well-ve-covered graphs}}\\
\cmidrule(l){2-5}
&
\multicolumn{2}{c}{\textbf{Well-ve-dominated}}
&
\multicolumn{2}{c}{\textbf{Proper well-ve-covered}}\\
\cmidrule(lr){2-3}
\cmidrule(l){4-5}
\textbf{Hypothesis}
& Bound & Equality / Example
& Bound & Example / Status\\
\midrule

$\delta(G)\ge2$
& $g\le9$ & $G\cong C_9$
& $g\le8$ & Open\\

Bipartite, $\delta(G)\ge2$
& $g\le6$ & $G\cong C_6$
& $g=4$ & $H_{k,r}$, $k\ge2$\\

$\delta(G)\ge3$
& $g\le7$ & Open
& $g\le7$ & Open\\

Bipartite, $\delta(G)\ge3$
& $g=4$ & $K_{k,k}$, $k\ge3$
& $g=4$ & $H_{k,r}$, $k\ge3$\\

\bottomrule
\end{tabular*}
\end{table}

We also show that for well-ve-covered graphs without isolated
vertices and with girth at least eight, the domination number
equals the common cardinality of their minimal independent
ve-dominating sets.
{{ Finally, we conjecture that no connected well-ve-covered graph with minimum
degree at least two has girth eight, and that none with minimum degree at least
three has girth seven. Together with our equality characterization, the first
conjecture would imply that $C_9$ is the unique such graph with girth greater
than seven.}}

The rest of the paper is organized as follows.
Section~\ref{sec:preliminaries} introduces notation and {terminology}. Section~\ref{sec:main} proves the girth bounds for
well-ve-covered graphs and the {bipartite equality theorem.
Section~\ref{sec:equality-nine} proves the girth-nine equality
theorem.} Section~\ref{sec:conclusion} records consequences for
well-ve-dominated and proper well-ve-covered graphs and concludes
with sharpness questions and two conjectures.

\section{Preliminaries}\label{sec:preliminaries}

All graphs are finite, simple and undirected. We write $V(G)$, $E(G)$,
$N(v)$ and $N[v]$ for the vertex set, edge set, open neighborhood
and closed neighborhood, respectively. For $D\subseteq V(G)$,
put $N(D)=\bigcup_{v\in D}N(v)$ and $N[D]=\bigcup_{v\in D}N[v]$. We write $d_G(v)=|N(v)|$, or $d(v)$ when $G$ is clear.
{We write $P_n$ for the path on $n$ vertices and,
for $n\ge 3$, $C_n$ for the cycle on $n$ vertices. A forest is an
acyclic graph, and a tree is a connected forest. The girth of a graph
containing a cycle is the length of a shortest cycle.}
The minimum degree and girth of $G$ are denoted by $\delta(G)$ and
$g(G)$, respectively, with $g(G)=\infty$ for forests.

A set $D$ is \emph{dominating} if $N[D]=V(G)$, and its minimum
cardinality is the ordinary domination number $\gamma(G)$.
{{ A set $P\subseteq V(G)$ is a \emph{$2$-packing} if $N[u]\cap N[v]=\emptyset$
for all distinct $u,v\in P$, and the \emph{packing number} $\rho_2(G)$ is the
maximum cardinality of a $2$-packing. Since every dominating set {nontrivially intersects} each of
the pairwise disjoint sets $N[u]$, $u\in P$, we have $\rho_2(G)\le\gamma(G)$.
An \emph{efficient dominating set} is a dominating set that is also a
$2$-packing; equivalently, the sets $N[d]$, $d\in D$, partition $V(G)$.
If $G$ has an efficient dominating set $D$, then
$|D|=\gamma(G)=\rho_2(G)$~\cite{BBS88}.}}
A vertex $v$ \emph{ve-dominates} an edge $ab$ if
$v\in N[a]\cup N[b]$. A set $D\subseteq V(G)$ is
\emph{ve-dominating} if every edge of $G$ is
ve-dominated by some vertex of $D$.
The minimum cardinality of such a set is the
\emph{vertex-edge domination number} $\gamma_{ve}(G)$.
Following Caro and Hansberg~\cite{CH17}, a set
$D\subseteq V(G)$ is an \emph{isolating set} if
$G-N[D]$ is edgeless, and the minimum cardinality
of an isolating set is the \emph{isolation number}
$\iota(G)$. Clearly, $D$ is ve-dominating if and
only if it is isolating. Consequently,
$\gamma_{ve}(G)=\iota(G)$.
A ve-dominating set is \emph{minimal} if none of
its proper subsets is ve-dominating.
A graph is \emph{well-ve-covered} if all its minimal independent
ve-dominating sets have the same cardinality.
A graph is \emph{well-ve-dominated} if all its minimal ve-dominating
sets have the same cardinality. Every well-ve-dominated graph is well-ve-covered; however, the converse is not.
We call a well-ve-covered graph that is not well-ve-dominated \emph{proper}.
An edge $ab$ is \emph{private} for $d\in D$ if
$D\cap(N[a]\cup N[b])=\{d\}$.
We use the standard private-edge criterion in
\cite{BCHH16}: a ve-dominating set $D$
is minimal if and only if every vertex of $D$ has a
private edge.
{{ 
\begin{observation}\label{obs:cycles}
Every minimal ve-dominating set of $C_6$ and $C_9$ has size two and three, respectively. Thus, both cycles are well-ve-dominated, and therefore also well-ve-covered.
\end{observation}
}}
 
{{ A vertex of degree at least three is a \emph{branch vertex}. Let $G$ be a
connected graph with $\delta(G)\ge2$ that is not a cycle. A \emph{thread} of
$G$ is a path or cycle of $G$ whose two ends are branch vertices (equal, in
the case of a cycle) and whose internal vertices all have degree two in $G$;
its \emph{length} is its number of edges, and a thread with equal ends is
\emph{returning}. Every edge of $G$ lies in exactly one thread.
\emph{Suppressing the threads} means replacing each thread by a single edge
joining its ends; the result is a multigraph on the branch vertices, called
the \emph{core} of $G$ when it is simple. Each core edge is assigned the
length of its thread.}}

Fix a root $r$ and let
$L_i=\{v\in V(G):\operatorname{dist}_G(r,v)=i\}$ and
$B_i=\bigcup_{j=0}^{i}L_j$.
When $G[B_3]$ is a tree, for each $b\in L_1$ let $X_b$
be the set of vertices of $L_3$ whose unique path to $r$
in $G[B_3]$ passes through $b$, and put $Y_b=N(X_b)\cap L_4$.
The sets $Y_b$ need not be disjoint. 
{{We call $L_i$ the $i$th \emph{layer} and $B_i$ the \emph{ball} of radius $i$
around $r$; a neighbor of $v\in L_i$ in $L_{i+1}$ is a \emph{child} of $v$,
and $v$ is a \emph{parent} of it.}}
Figure~\ref{fig:distance-layers} illustrates this notation;
only representative vertices and tree edges are shown.

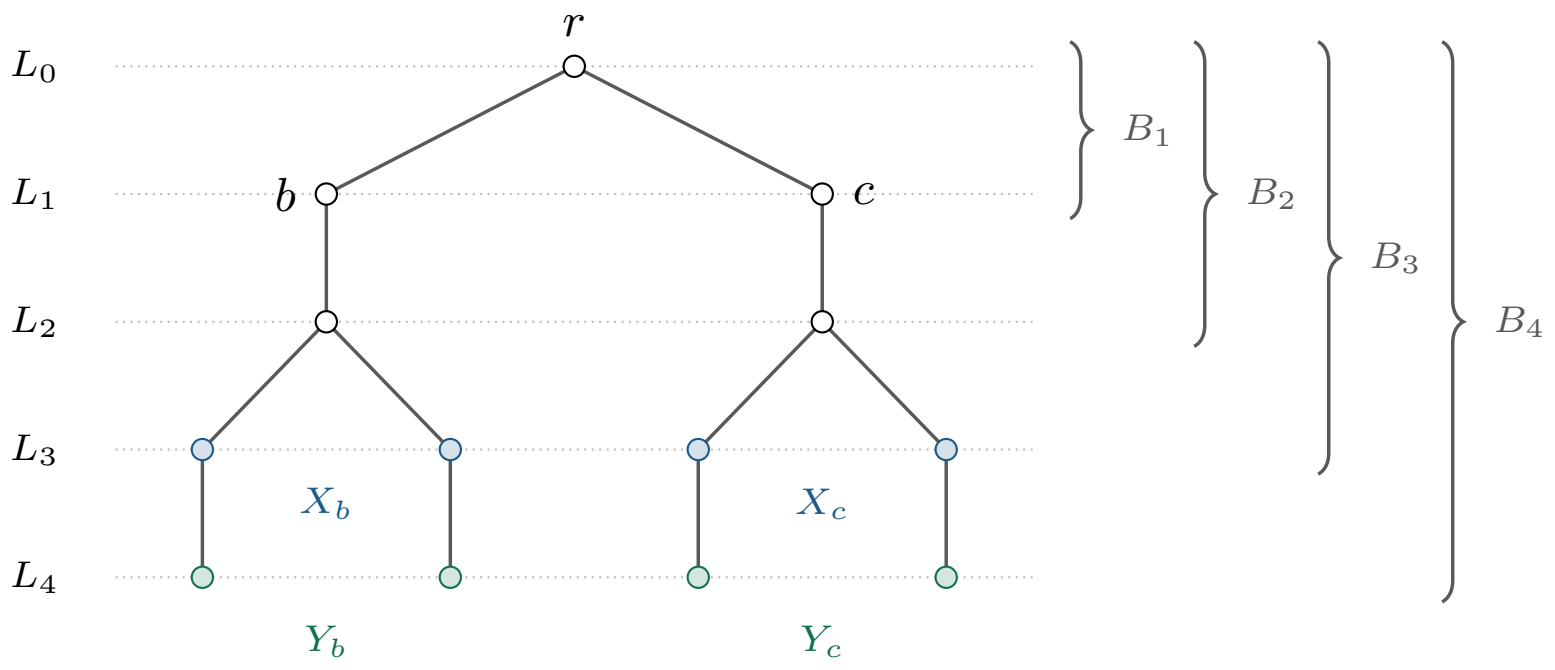
\begin{figure}[htbp]
\centering
\begin{tikzpicture}[
    x=.82cm,y=.65cm,
    every node/.style={font=\small},
    layer/.style={font=\scriptsize,anchor=east},
    vertex/.style={
        circle,draw=black,fill=white,
        minimum size=4pt,inner sep=0pt
    },
    parent/.style={
        circle,draw=veblue,fill=veblue!18,
        minimum size=4pt,inner sep=0pt
    },
    child/.style={
        circle,draw=vegreen,fill=vegreen!18,
        minimum size=4pt,inner sep=0pt
    },
    treeedge/.style={
        draw=black!65,line width=.65pt
    }
]

\coordinate (r)   at (0,0);
\coordinate (b)   at (-2,-1.3);
\coordinate (c)   at (2,-1.3);
\coordinate (zb)  at (-2,-2.6);
\coordinate (zc)  at (2,-2.6);
\coordinate (xb1) at (-3,-3.9);
\coordinate (xb2) at (-1,-3.9);
\coordinate (xc1) at (1,-3.9);
\coordinate (xc2) at (3,-3.9);
\coordinate (yb1) at (-3,-5.2);
\coordinate (yb2) at (-1,-5.2);
\coordinate (yc1) at (1,-5.2);
\coordinate (yc2) at (3,-5.2);

\foreach \yy in {0,-1.3,-2.6,-3.9,-5.2}{
    \draw[densely dotted,black!25]
        (-3.7,\yy)--(3.7,\yy);
}

\foreach \u/\v in {
    r/b,r/c,
    b/zb,c/zc,
    zb/xb1,zb/xb2,
    zc/xc1,zc/xc2,
    xb1/yb1,xb2/yb2,
    xc1/yc1,xc2/yc2%
}{
    \draw[treeedge] (\u)--(\v);
}

\node[vertex,label=above:$r$] at (r) {};
\node[vertex,label=left:$b$] at (b) {};
\node[vertex,label=right:$c$] at (c) {};
\node[vertex] at (zb) {};
\node[vertex] at (zc) {};

\node[parent] at (xb1) {};
\node[parent] at (xb2) {};
\node[parent] at (xc1) {};
\node[parent] at (xc2) {};

\node[child] at (yb1) {};
\node[child] at (yb2) {};
\node[child] at (yc1) {};
\node[child] at (yc2) {};

\node[layer] at (-4,0) {$L_0$};
\node[layer] at (-4,-1.3) {$L_1$};
\node[layer] at (-4,-2.6) {$L_2$};
\node[layer] at (-4,-3.9) {$L_3$};
\node[layer] at (-4,-5.2) {$L_4$};


\foreach \xx/\bottom/\label in {
    4.0/-1.55/1,
    5.0/-2.85/2,
    6.0/-4.15/3,
    7.0/-5.45/4
}{
    \draw[
        decorate,
        decoration={brace,amplitude=4pt},
        line width=.65pt,
        black!65
    ]
    (\xx,0.25) -- (\xx,\bottom)
    node[
        midway,
        right=6pt,
        font=\scriptsize
    ] {$B_{\label}$};
}

\node[font=\scriptsize,text=veblue]
    at (-2,-4.45) {$X_b$};
\node[font=\scriptsize,text=veblue]
    at (2,-4.45) {$X_c$};
\node[font=\scriptsize,text=vegreen]
    at (-2,-5.85) {$Y_b$};
\node[font=\scriptsize,text=vegreen]
    at (2,-5.85) {$Y_c$};

\end{tikzpicture}
\caption{Layers $L_i$ and balls $B_i$ around a root $r$; the sets
$X_b,X_c\subseteq L_3$ and $Y_b,Y_c\subseteq L_4$ assuming that $G[B_3]$ is a tree.}
\label{fig:distance-layers}
\end{figure}

\section{Girth bounds for well-ve-covered graphs}
\label{sec:main}

We establish girth bounds for well-ve-covered graphs under
minimum degree and bipartiteness conditions. Building on
the private-edge exchanges of Boutrig et al.~\cite[Proposition~2
and Theorem~4]{BCM25} and the efficient-domination arguments of Lewis~\cite[Theorem~65]{Lewis2007},
we develop arguments that exploit girth constraints to
preserve independence and minimality in graphs with cycles.
Since our results require only uniformity among minimal
independent ve-dominating sets, they also apply to the
stronger class of well-ve-dominated graphs.

We begin by establishing a general upper bound on girth
under minimum degree at least two.
{
\begin{lemma}\label{lem:layer-obstruction}
Let $G$ be a well-ve-covered graph with $\delta(G)\ge2$ and $g(G)\ge8$, and
let $r\in V(G)$. Then $G[B_3]$ is a tree, every vertex of $L_3$ has a
neighbor in $L_4$, and no independent set $P\subseteq L_4$ satisfies
$L_3\subseteq N(P)$.
\end{lemma}}
\begin{proof}
{
Since $g(G)\ge8$, the graph $G[B_3]$ is a tree.  Consequently, each vertex of
$L_3$ has a neighbor in $L_4$ as $G$ has minimum degree at least two. We claim that no independent set
$P\subseteq L_4$ satisfies $L_3\subseteq N(P)$.
Suppose such a set $P$ exists.
Extend $P$ to a maximal independent set $A$ of $G-B_3$.
Then $\{r\}\cup A$ is ve-dominating: $A$ dominates every vertex
outside $B_3$, $r$ covers all edges incident to a vertex in  $B_1$, and $P$
covers the edges between $L_2$ and $L_3$.
}

{
Choose $A'\subseteq A$ inclusion-minimal such that
$\{r\}\cup A'$ remains ve-dominating, and put
$T=N(r)\cup A'$.
The set $T$ is independent and ve-dominating.
For each $a\in N(r)$, choose a child $z_a\in L_2$;
the edge $az_a$ is private for $a$ in $T$ since
$G[B_3]$ is a tree.
Every $q\in A'$ has a private edge $e$ with respect to
$\{r\}\cup A'$. Suppose $e$ is not private for $q$ in $T$. Then $e$ is ve-dominated by a
vertex of $L_1$ but not by $r$, so $e$ has an end in $L_2$ and no end in
$B_1$; that is, $e=tx$ with $t\in L_2$ and $x\in L_3$. Since
$q\notin B_3$ ve-dominates $tx$, we have $q\in L_4$ and $qx\in E(G)$.
Now $qx$ is private for $q$ in $T$: no other member of $A'$
is adjacent to $x$ as we have assumed $tx$ is private for $q$, or to $q$ as $A'$ is independent, and no vertex in $L_1$ covers $qx$.
Figure~\ref{fig:boundary-repair} illustrates this repair.
Thus $T$ is minimal. However, the independent set
$\{r\}\cup A'$ contains a minimal ve-dominating set of
size at most $|A'|+1$, whereas
$|T|=|A'|+d(r)>|A'|+1$.
This contradicts well-ve-coveredness. 
}
\end{proof}

\begin{theorem}\label{thm:girth}
Every connected well-ve-covered graph $G$ with $\delta(G)\ge2$
has $g(G)\le9$.
\end{theorem}

\begin{proof}
{
Suppose $g(G)\ge10$ and fix $r\in V(G)$. Then $G[B_4]$ is a tree, since
otherwise $G$ contains a cycle of length at most nine. Thus $L_4$ is
independent, and $L_3\subseteq N(L_4)$ by Lemma~\ref{lem:layer-obstruction},
contradicting the same lemma with $P=L_4$.}
\end{proof}

\begin{figure}[tbp]
\centering
\begin{minipage}[t]{4.25cm}\centering
\begin{tikzpicture}[x=.72cm,y=.70cm]
\foreach \v/\xx in {r/0,a/1,t/2,x/3,q/4}
 {\coordinate (\v) at (\xx,0);}
\draw[veedge] (r)--(a)--(t)--(x)--(q);
\draw[veprivate] (t)--(x);
\foreach \v in {a,t,x}
 {\node[vevertex,label={[velabel]above:$\v$}] at (\v) {};}
\foreach \v in {r,q}
 {\node[veguard,label={[velabel]above:$\v$}] at (\v) {};}
\node[velabel] at (2,-.65)
 {$\{r\}\cup A':\quad tx\text{ private for }q$};
\end{tikzpicture}
\end{minipage}\hspace{.4cm}
\begin{minipage}[t]{4.25cm}\centering
\begin{tikzpicture}[x=.72cm,y=.70cm]
\foreach \v/\xx in {r/0,a/1,t/2,x/3,q/4}
 {\coordinate (\v) at (\xx,0);}
\draw[veedge] (r)--(a)--(t)--(x)--(q);
\draw[veprivate] (a)--(t) (x)--(q);
\foreach \v in {r,t,x}
 {\node[vevertex,label={[velabel]above:$\v$}] at (\v) {};}
\foreach \v in {a,q}
 {\node[veselected,label={[velabel]above:$\v$}] at (\v) {};}
\node[velabel] at (2,-.65)
 {$N(r)\cup A':\quad qx\text{ private for }q$};
\end{tikzpicture}
\end{minipage}
\caption{Private-edge repair: the private edge of $q$ changes from $tx$ to $qx$. Only one branch is shown.}
\label{fig:boundary-repair}
\end{figure}
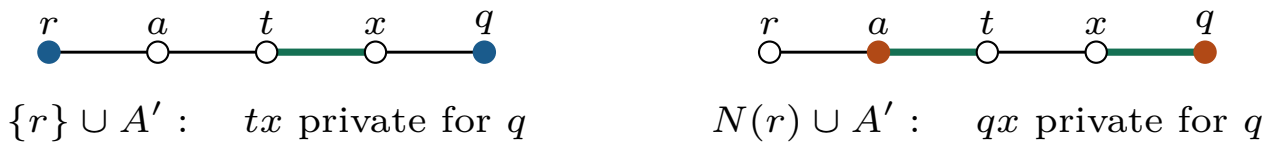

\begin{remark}\label{cor:sharp-nine}
The bound in Theorem~\ref{thm:girth} is sharp: by
Observation~\ref{obs:cycles}, $C_9$ is well-ve-covered, with all minimal
independent ve-dominating sets of size three. In fact, $C_9$ is
well-ve-dominated, so the bound is sharp for this smaller class as well.
\end{remark}

To obtain a stronger bound under minimum degree at least
three, we turn to the relationship between ve-domination
and ordinary domination. The first step is to show that,
at sufficiently large girth, a minimal independent
ve-dominating set can also dominate all vertices.

{
\begin{proposition}
\label{pro:domination-bridge}
Let $G$ be a well-ve-covered graph without isolated vertices
and with $g(G)\ge8$. Then every minimal independent ve-dominating set $D$
of $G$ for which $|N[D]|$ is maximum is a dominating set. In particular,
some minimal independent ve-dominating set of $G$ is a dominating set.
\end{proposition}
}

\begin{proof}
{
Let $\mathcal D$ denote the family of minimal independent ve-dominating sets
$D$ of $G$ for which $|N[D]|$ is maximum. For $D\in\mathcal D$ put
$Z=V(G)\setminus N[D]$, and for $v\in D$ write
\[
E_v=\{p\notin D:N(p)\cap D=\{v\}\}
\quad\text{and}\quad
A_v=\{p\in E_v:N(p)\cap Z\ne\varnothing\}.
\]
We call the vertices of $E_v$ the \emph{private neighbors} of $v$; the sets
$Z$, $E_v$ and $A_v$ depend on $D$. The set $Z$ is independent, since $D$ is
ve-dominating, and each $E_v$ is independent, since $G$ has no triangle.
Moreover, $E_v\ne\varnothing$ for every $v\in D$: as $D$ is independent,
every private edge for $v$ has an endpoint in $E_v$, and conversely $vp$ is a
private edge for $v$ whenever $p\in E_v$. We show that every
$D\in\mathcal D$ is a dominating set, that is, $Z=\varnothing$.
}

{
\noindent\emph{\textbf{Step 1:} Singleton private-neighbor swaps.}
Let $D\in\mathcal D$ and suppose $E_v=\{p\}$ for some $v\in D$. Put
$D'=(D\setminus\{v\})\cup\{p\}$. This set is independent, because $v$ is the
only neighbor of $p$ in $D$. Furthermore $N[D']\supseteq N[D]$: the vertex
$p$ dominates $v$, and every neighbor of $v$ other than $p$ is adjacent to a
vertex of $D\setminus\{v\}$. Hence $D'$ is ve-dominating. Since $|D'|=|D|$,
well-ve-coveredness implies that $D'$ is minimal. Maximality of $|N[D]|$
therefore gives $N[D']=N[D]$, so that $D'\in\mathcal D$ and
$N(p)\cap Z=\varnothing$.
}

{
\noindent\emph{\textbf{Step 2a:} $|A_v|\ne1$ for all $D\in\mathcal D$ and
$v\in D$.}
Suppose not. Among all pairs $(D,v)$ with $D\in\mathcal D$, $v\in D$ and
$|A_v|=1$, choose one minimizing $|E_v|$, and write $A_v=\{p\}$.
Step~1 gives $|E_v|\ge2$.
}

{
We claim that no $q\in E_v\setminus\{p\}$ is adjacent to a vertex $t$ with
$E_d=\{t\}$ for some $d\in D\setminus\{v\}$. Otherwise put
$D'=(D\setminus\{d\})\cup\{t\}$. By Step~1, $D'\in\mathcal D$ and
$N[D']=N[D]$, so $Z$ is unchanged. With respect to $D'$, the set of private
neighbors of $v$ is $E_v\setminus\{q\}$: the vertex $q$ is lost because it is
adjacent to $t$; no other $q'\in E_v$ is adjacent to $t$, since $vqtq'v$ would
be a four-cycle; and no vertex $s$ is gained, since such an $s$ would satisfy
$N(s)\cap D=\{v,d\}$ and $vsdtqv$ would be a five-cycle. Hence $A_v=\{p\}$
also with respect to $D'$, while $|E_v|$ has decreased, contradicting the
choice of $(D,v)$.
}

{
Now choose $z\in N(p)\cap Z$ and $q\in E_v\setminus\{p\}$, and put
$D^*=(D\setminus\{v\})\cup\{z,q\}$. This set is independent, since
$zq\in E(G)$ would give the four-cycle $vpzqv$. It is ve-dominating: $v$ and
$p$ are dominated by $q$ and $z$, respectively, and the only newly undominated
vertices belong to $E_v\setminus\{p,q\}$, an independent set with no neighbor
in $Z$.
}

{
We show that $D^*$ is minimal. The edge $pz$ is private for $z$ and the edge
$vq$ is private for $q$. Let $d\in D\setminus\{v\}$. The edge $du$ is private
for $d$ with respect to $D^*$ whenever $u\in E_d$ has no neighbor in $\{z,q\}$.
If $E_d=\{t\}$, then $t$ is not adjacent to $z$ by Step~1, and not adjacent to
$q$ by the claim above. If $|E_d|\ge2$, then each of $z,q$ has at most one
neighbor in $E_d$, since two would give a four-cycle through $d$; so if every
vertex of $E_d$ had a neighbor in $\{z,q\}$, then $E_d=\{s,t\}$ with
$qs,zt\in E(G)$, giving the seven-cycle $vqsdtzpv$. Thus every vertex of $D^*$
has a private edge, and $D^*$ is a minimal independent ve-dominating set of
size $|D|+1$, contradicting well-ve-coveredness.
}

{
\noindent\emph{\textbf{Step 2b:} $A_v=\varnothing$ for all $D\in\mathcal D$
and $v\in D$.}
Suppose not. Among all pairs $(D,v)$ with $D\in\mathcal D$, $v\in D$ and
$A_v\ne\varnothing$, choose one with $k=|A_v|$ minimum. By Step~2a, $k\ge2$.
Write $A_v=\{p_1,\ldots,p_k\}$, choose $z_i\in N(p_i)\cap Z$ for
$2\le i\le k$, and put
\(
X=\{p_1,z_2,\ldots,z_k\}
\) and \(
D^*=(D\setminus\{v\})\cup X.
\)
The selected vertices and their private edges are illustrated in
Figure~\ref{fig:bridge-exchange}.
}

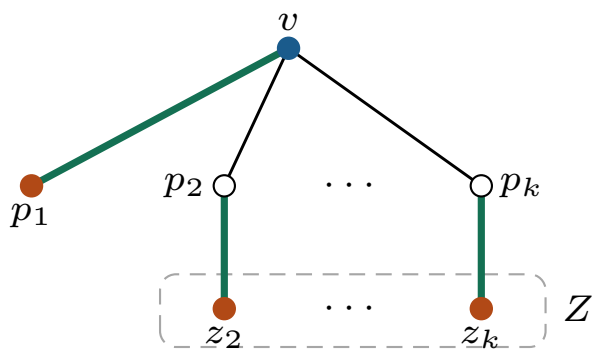
\begin{figure}[htbp]
\centering
\begin{tikzpicture}[x=.85cm,y=.65cm]
\coordinate (v) at (0,2);
\coordinate (p1) at (-2,.6);
\coordinate (p2) at (-.5,.6);
\coordinate (pk) at (1.5,.6);
\coordinate (z2) at (-.5,-.65);
\coordinate (zk) at (1.5,-.65);
\path[draw=black!35,densely dashed,rounded corners=3pt]
 (-1,-1.04) rectangle (2,-.30);
\node[velabel,anchor=west] at (2.08,-.65) {$Z$};
\draw[veedge] (v)--(p1) (v)--(p2) (v)--(pk)
              (p2)--(z2) (pk)--(zk);
\draw[veprivate] (v)--(p1) (p2)--(z2) (pk)--(zk);
\node[veguard,label={[velabel]above:$v$}] at (v) {};
\node[veselected,label={[velabel]below:$p_1$}] at (p1) {};
\node[vevertex,label={[velabel]left:$p_2$}] at (p2) {};
\node[vevertex,label={[velabel]right:$p_k$}] at (pk) {};
\node[veselected,label={[velabel]below:$z_2$}] at (z2) {};
\node[veselected,label={[velabel]below:$z_k$}] at (zk) {};
\node[velabel] at (.5,.6) {$\cdots$};
\node[velabel] at (.5,-.65) {$\cdots$};
\end{tikzpicture}
\caption{The exchange in Step~2b. Orange vertices replace $v$; green edges
are their private edges.}
\label{fig:bridge-exchange}
\end{figure}

{
The vertices $z_2,\ldots,z_k$ are distinct, and $p_1$ is adjacent to none of
them, since either failure gives a four-cycle through $v$. Hence $D^*$ is
independent. It is ve-dominating: $v$ is dominated by $p_1$ and each $p_i$
with $i\ge2$ is dominated by $z_i$, while the only newly undominated vertices
lie in $E_v\setminus A_v$, which is independent and has no neighbor in $Z$.
The edge $vp_1$ is private for $p_1$, and $p_iz_i$ is private for $z_i$: for
$i\ne j$, an edge $z_jp_i$ would give the four-cycle $vp_jz_jp_iv$.
It remains to show that every $d\in D\setminus\{v\}$ keeps a private edge,
that is, some vertex of $E_d$ has no neighbor in $X$.
}

{
Suppose first that $E_d=\{t\}$ and $t$ has a neighbor in $X$. By Step~1,
$N(t)\cap Z=\varnothing$, so $t$ is adjacent to none of $z_2,\dots,z_k$, and
hence $tp_1\in E(G)$. Put $D'=(D\setminus\{d\})\cup\{t\}$. By Step~1,
$D'\in\mathcal D$ and $N[D']=N[D]$, so $Z$ is unchanged. With respect to
$D'$, the set of private neighbors of $v$ is $E_v\setminus\{p_1\}$: the
vertex $p_1$ is lost because it is adjacent to $t$; no other $p\in E_v$ is
adjacent to $t$, since $vp_1tpv$ would be a four-cycle; and no vertex $s$ is
gained, since $vsdtp_1v$ would be a five-cycle. Hence
$A_v=\{p_2,\ldots,p_k\}$ with respect to $D'$, and $1\le|A_v|=k-1$,
contradicting the choice of $(D,v)$.
}

{
Suppose next that $|E_d|\ge2$ and every vertex of $E_d$ has a neighbor in $X$.
No vertex of $X$ has two neighbors in $E_d$, since this would give a
four-cycle through $d$. If $p_1$ had a neighbor $s\in E_d$, then any
$t\in E_d\setminus\{s\}$ would be adjacent to some $z_i$, giving the
seven-cycle $vp_1sdtz_ip_iv$. Hence every vertex of $E_d$ is adjacent to one
of $z_2,\dots,z_k\in Z$, and distinct vertices of $E_d$ are adjacent to
distinct $z_i$. Therefore $A_d=E_d$ and $2\le|A_d|\le k-1$, contradicting the
minimality of $k$.
}

{
Thus every vertex of $D^*$ has a private edge, so $D^*$ is a minimal
independent ve-dominating set of size $|D|+k-1>|D|$, contradicting
well-ve-coveredness. Therefore $A_v=\varnothing$ for every $D\in\mathcal D$
and every $v\in D$.
}

{
\noindent\emph{\textbf{Step 3:} Forcing domination.}
Fix $D\in\mathcal D$ and suppose that $Z\ne\varnothing$. Let $z\in Z$ and
choose $q\in N(z)$, which is possible since $G$ has no isolated vertices.
Then $q\notin Z$, as $Z$ is independent, and $q\notin D$, as $z\notin N[D]$;
so $q$ has a neighbor in $D$. If $q$ had exactly one neighbor $v$ in $D$,
then $q\in A_v$, contrary to Step~2b. Hence $U=N(q)\cap D$ has at least two
members. Put
\(
D''=(D\setminus U)\cup\{q\}.
\)
This set is independent, and every vertex of $U$ is dominated by $q$.
Two distinct vertices $d,e\in U$ have no common neighbor $s\ne q$, since
$dqesd$ would be a four-cycle. Hence every vertex that is dominated by $D$
but not by $D''$ has exactly one neighbor in $D$, and so lies in $E_d$ for
some $d\in U$. Consequently, every vertex not dominated by $D''$ belongs to
\[
Z\cup\bigcup_{d\in U}E_d .
\]
This set is independent: $Z$ and each $E_d$ are independent; no vertex of
$E_d$ has a neighbor in $Z$, because $A_d=\varnothing$; and an edge $pp'$
with $p\in E_d$, $p'\in E_e$ and $d\ne e$ would give the five-cycle $dpp'eqd$.
Therefore $D''$ is an independent ve-dominating set of size
$|D|-|U|+1<|D|$. It contains a minimal independent ve-dominating set smaller
than $D$, contradicting well-ve-coveredness. Consequently $Z=\varnothing$,
and $D$ dominates $G$.
}
\end{proof}

\noindent {
The maximality condition cannot be dropped. For instance, in $C_9$ with vertices
$0,1,\dots,8$ in cyclic order, the set $\{0,2,5\}$ is a minimal independent
ve-dominating set that does not dominate the vertex $7$, whereas
$\{0,3,6\}$ is a dominating set.}

The preceding proposition guarantees a minimal independent
ve-dominating set that also dominates the vertices of $G$.
Under the same girth condition, such a set must in fact
dominate efficiently.

\begin{lemma}\label{lem:wvc-efficient-domination}
Let $G$ be well-ve-covered, without isolated vertices and with
$g(G)\ge8$. Every independent dominating set having the same
cardinality as a minimal independent ve-dominating set is efficient.
\end{lemma}

\begin{proof}
Let $D$ be such an independent dominating set.
If $x\notin D$ has at least two neighbors in $D$,
put $U=N_G(x)\cap D$.
The set $(D\setminus U)\cup\{x\}$ is independent
and smaller than $D$.
Any edge not ve-dominated would join two neighbors
of vertices in $U$, giving a triangle or a five-cycle
through $x$.
Thus the new set is ve-dominating,
contrary to well-ve-coveredness.
Hence $D$ is efficient.
\end{proof}

Since every efficient dominating set has cardinality $\gamma(G)=\rho_2(G)$,
Proposition~\ref{pro:domination-bridge} and
Lemma~\ref{lem:wvc-efficient-domination} yield the following consequence.

\begin{corollary}\label{cor:wvc-domination}
Let $G$ be well-ve-covered, without isolated vertices and with $g(G)\ge8$.
Then $G$ has an efficient dominating set, and every minimal independent
ve-dominating set of $G$ has cardinality $\gamma(G)=\rho_2(G)$.
\end{corollary}

The existence of an efficient dominating set allows us
to exploit the structure of its neighborhood blocks.
Let $D$ be an efficient dominating set of $G$. For $h\in D$ we call the set
$C_h=N(h)$ the \emph{block} of $h$, and $h$ the \emph{center} of $C_h$.
The blocks partition $V(G)\setminus D$, and every vertex outside $D$ has
exactly one neighbor in $D$, namely the center of its block.

\begin{lemma}\label{lem:blocks}
Let $D$ be an efficient dominating set of a graph $G$ with $g(G)\ge7$. Then
every block is an independent set, and for distinct $h,h'\in D$ at most one
edge of $G$ has one end in $C_h$, the other in $C_{h'}$.
\end{lemma}
\begin{proof}
An edge inside $C_h$ would form a triangle with $h$. Two edges between $C_h$
and $C_{h'}$ would, together with $h$ and $h'$, form a cycle of length four
(if they share an end) or six.
\end{proof}

The next lemma provides the key restriction needed
to strengthen the general girth bound.

\begin{lemma}\label{lem:low-center}
Every efficient dominating set of a connected well-ve-covered
graph $G$ with $\delta(G)\ge2$ and $g(G)\ge8$ contains a
vertex of degree two.
\end{lemma}

\begin{proof}
Let $D$ be an efficient dominating set. Its size is $\gamma(G)=\rho_2(G)$, which is the common minimal
independent cardinality by Corollary~\ref{cor:wvc-domination}.
Suppose every $d\in D$ has degree at least three.
{Put $H=G-D$. By Lemma~\ref{lem:blocks}, each block is independent and at most one edge joins vertices of two given blocks.}
Every vertex of $H$ has a neighbor in $H$,
since $\delta(G)\ge2$.

Fix $d\in D$, distinct $a,b\in C_d$,
and $H$-edges $ax,by$, with
$x\in C_e$ and $y\in C_f$.
The centers $d,e,f$ are distinct
by Lemma~\ref{lem:blocks}.
Choose $z\in C_e\setminus\{x\}$ and
$w\in C_f\setminus\{y\}$ so that
$zw\notin E(G)$ and the possible $C_e$--$C_f$ edge
is ve-dominated by $\{z,w\}$. 
If there is no such edge, any choices work.
Otherwise write it as $z_0w_0$.
A five- or seven-cycle excludes
$z_0=x$ or $w_0=y$.
Take $z=z_0$ and
$w\in C_f\setminus\{y,w_0\}$.

Set $T=\{a,b,z,w\}$ and
$S=(D\setminus\{d,e,f\})\cup T$.
This set is independent: {centers in $D\setminus \{d, e, f\}$} have no
neighbor in $T$, and Lemma~\ref{lem:blocks} excludes every possible edge within $T$
except $zw$, which was excluded by choice.
{It is ve-dominating. Every edge with an end in $N[h]$, $h\in D\setminus\{d,e,f\}$,
is ve-dominated by $h$, and every edge incident with $d$, $e$ or $f$ is
ve-dominated by $a$, $z$ or $w$, respectively. Every remaining edge has its ends
in two of the blocks $C_d,C_e,C_f$, and is therefore $ax$, $by$ or $z_0w_0$
(if it exists); these are ve-dominated by $a$, $b$ and $z$.

We show that $S$ is minimal. The edges $ez$ and $fw$ are private for $z$ and $w$:
$N[e]\cap S=\{z\}$, $N[f]\cap S=\{w\}$, and $z,w$ have no neighbor in the
independent set $S$. Consider $ax$. We have $N[a]\cap S=\{a\}$, and a vertex of
$S\setminus\{a\}$ adjacent to $x$ lies in $T$, because $e\notin S$ is the only
neighbor of $x$ in $D$. It is not $b$ (as $ax$ is the only edge between $C_d$
and $C_e$), not $z$ (as $C_e$ is independent), and not $w$, since
$xw\in E(G)$ would give the seven-cycle $daxwfybd$. Thus $ax$ is private for
$a$. Symmetrically $by$ is private for $b$, since $yz\in E(G)$ would give the
seven-cycle $dbyzexad$. Figure~\ref{fig:three-center-exchange} illustrates
these private edges.

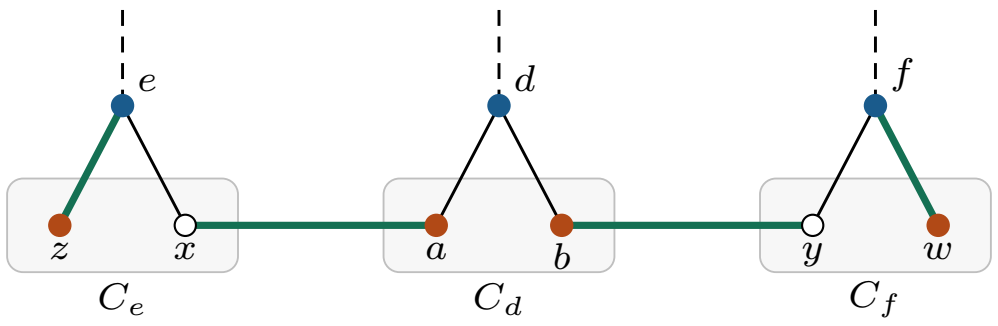
\begin{figure}[htbp]
\centering
\begin{tikzpicture}[x=.83cm,y=.72cm]
\foreach \cc/\xx/\ll in {e/-3/C_e,d/0/C_d,f/3/C_f}{
 \path[draw=black!25,fill=black!3,rounded corners=3pt,line width=.35pt]
 ({\xx-.92},-.43) rectangle ({\xx+.92},.43);
 \coordinate (\cc) at (\xx,1.1);
 \draw[veedge,densely dashed] (\cc)--(\xx,2);
 \node[velabel] at (\xx,-.68) {$\ll$};
}
\coordinate (x) at (-2.5,0);
\coordinate (z) at (-3.5,0);
\coordinate (a) at (-.5,0);
\coordinate (b) at (.5,0);
\coordinate (y) at (2.5,0);
\coordinate (w) at (3.5,0);

\draw[veedge]
 (e)--(x) (e)--(z)
 (d)--(a) (d)--(b)
 (f)--(y) (f)--(w)
 (a)--(x) (b)--(y);

\draw[veprivate]
 (a)--(x) (b)--(y)
 (e)--(z) (f)--(w);

\foreach \vv in {d,e,f}
 {\node[veguard,label={[velabel]above right:$\vv$}] at (\vv) {};}
\foreach \vv in {x,y}
 {\node[vevertex,label={[velabel]below:$\vv$}] at (\vv) {};}
\foreach \vv in {a,b,z,w}
 {\node[veselected,label={[velabel]below:$\vv$}] at (\vv) {};}
\end{tikzpicture}
\caption{The three-center exchange in
Lemma~\ref{lem:low-center}.}
\label{fig:three-center-exchange}
\end{figure}

Finally, let $h\in D\setminus\{d,e,f\}$. Since at most one edge has its ends in
two given blocks, $a$ and $b$ together have at most one neighbor in $C_h$, and
each of $z,w$ has at most one. Moreover, $a$ and $z$ do not both have a
neighbor in $C_h$: if $au,zu'\in E(G)$ with $u,u'\in C_h$, then $axezua$
(if $u=u'$) or $axezu'hua$ (if $u\ne u'$) is a cycle of length five or seven.
Symmetrically, using the path $byfw$, $b$ and $w$ do not both have a neighbor
in $C_h$. Consequently at most two vertices of $C_h$ have a neighbor in $T$:
three such vertices would require a neighbor of $a$ or $b$, a neighbor of $z$
and a neighbor of $w$ in $C_h$, and hence one of the two excluded pairs.
Since $|C_h|\ge3$, some $u\in C_h$ has no neighbor in $T$, and $hu$ is private
for $h$.
Thus $S$ is a minimal independent ve-dominating set with $|S|=|D|+1$,
whereas every such set has size $|D|$ by Corollary~\ref{cor:wvc-domination};
this contradicts well-ve-coveredness.
}
\end{proof}

\noindent
Thus, in a connected well-ve-covered graph with minimum degree at least two and
girth at least eight, efficient dominating sets exist and each of them
contains a vertex of degree two. This yields a stronger girth bound when the
minimum degree is at least three.

{\begin{theorem}\label{thm:delta3-girth}
Every connected well-ve-covered graph $G$ with $\delta(G)\ge3$
satisfies $g(G)\le7$.
\end{theorem}}

\begin{proof}
Suppose, to the contrary, that $g(G)\ge8$.
By Proposition~\ref{pro:domination-bridge} and
Lemma~\ref{lem:wvc-efficient-domination},
$G$ admits an efficient dominating set.
Lemma~\ref{lem:low-center} then guarantees a vertex of
degree two, contradicting $\delta(G)\ge3$.
\end{proof}

\subsection{Bipartite bounds and the equality case}
\label{subsec:bipartite-girth}

We now turn to bipartite well-ve-covered graphs, where
the absence of short cycles imposes stronger local
restrictions. Our starting point is a neighborhood
exchange that forces every {induced $P_3$} to lie on
a six-cycle containing a degree-two vertex.

\begin{lemma}
\label{lem:bipartite-angle}
Let $G$ be a connected bipartite well-ve-covered
graph with $\delta(G)\ge2$ and no four-cycle.
Then every {induced $P_3$} $c_i x c_j$ lies on a
six-cycle whose vertex opposite $x$ has degree two.
\end{lemma}

\begin{proof}
Let $(A,B)$ be a bipartition with $x\in A$, and put
$F_i=N(c_i)\setminus\{x\}$ and
$F_j=N(c_j)\setminus\{x\}$.
Since $G$ has no four-cycle, $F_i$ and $F_j$
are disjoint, and every vertex of
$B\setminus N(x)$ has at most one neighbor
in each of them.
{Suppose that no vertex $b\in B\setminus N(x)$ satisfies
$N(b)\subseteq F_i\cup F_j$; that is, every vertex of $B\setminus N(x)$ has a
neighbor in $A\setminus(F_i\cup F_j\cup\{x\})$. Choose an inclusion-minimal
set $Q\subseteq A\setminus(F_i\cup F_j\cup\{x\})$ dominating $B\setminus N(x)$.}
Put
\(
C=\{c\in N(x):N(c)\cap Q=\varnothing\}.
\)
Then $c_i,c_j\in C$, so $|C|\ge2$.
The set $T=Q\cup C$ is independent by the definition of $C$,
and ve-dominates $G$.
Indeed, every vertex of $B\setminus N(x)$
is adjacent to {a vertex in} $Q$, while every vertex
of $N(x)$ is adjacent to {a vertex in} $Q$ or belongs
to $C$.

We show that $T$ is minimal.
For $c\in C$, choose any
$a\in N(c)\setminus\{x\}$.
The edge $ca$ is private for $c$:
no vertex of $Q$ is adjacent to $c$,
and no other vertex of $C$ is adjacent
to $a$, since $G$ has no four-cycle.
For each $q\in Q$, minimality of $Q$
provides a vertex $b_q\in B\setminus N(x)$
with
\(
N(b_q)\cap Q=\{q\}.
\)
The edge $qb_q$ is private for $q$
with respect to $T$, since no vertex
of $C$ is adjacent to $q$ or $b_q$.
Thus $T$ is minimal.

On the other hand, $Q\cup\{x\}$ is independent and
ve-dominating, because it dominates
the entire part $B$, and
\(
|Q\cup\{x\}|=|Q|+1<|Q|+|C|=|T|.
\)
A minimal ve-dominating subset of
$Q\cup\{x\}$ is therefore smaller
than $T$, contradicting well-ve-coveredness.

Therefore some $b\in B\setminus N(x)$
satisfies $N(b)\subseteq F_i\cup F_j$.
Minimum degree and the absence of
four-cycles force $b$ to have exactly
one neighbor in each of $F_i,F_j$.
Consequently $d(b)=2$, and these
neighbors determine the required
six-cycle through $c_i x c_j$,
as illustrated in
Figure~\ref{fig:bipartite-angles}(a).
\end{proof}

The preceding lemma shows that every {induced $P_3$}
must belong to a highly constrained six-cycle.
We use this local property to rule out branch vertices,
leaving the six-cycle as the only possible graph
without a four-cycle.

\begin{theorem}
\label{thm:complete-six}
Let $G$ be connected and bipartite with
$\delta(G)\ge2$ and no four-cycle.
Then $G$ is well-ve-covered if and only if
$G\cong C_6$.
\end{theorem}

\begin{proof}
$C_6$ is well-ve-dominated and hence well-ve-covered by Observation~\ref{obs:cycles}. Conversely, suppose $G$ is well-ve-covered.
If $G$ is a cycle, {then Lemma~\ref{lem:bipartite-angle}
forces $G\cong C_6$}.
Assume that $G$ is not a cycle.

We first show that {every thread} has length at most two.
Suppose a thread has length at least three,
and write its last three edges as $pqsw$,
where $w$ is a branch vertex and $q,s$
have degree two.
Choose $t\in N(p)\setminus\{q\}$ and apply Lemma~\ref{lem:bipartite-angle} to the path $tpq$.
The resulting six-cycle is forced along $pqsw$,
so its vertex opposite $p$ is the branch vertex $w$,
a contradiction.
The same argument excludes returning
threads, whose lengths are at least six.
Thus all threads have length one or two.
Suppressing them gives a connected simple
core $H$ of minimum degree at least three.
Parallel core edges would expand to a
cycle of length at most four, contrary
to the hypothesis.

We next show that the core cannot contain
edges corresponding to threads of different lengths.
Suppose a branch vertex $x$ is incident
with both a two-thread $xiy$ and {a thread $xv$ of length one}; in particular, $v$ is
a branch vertex.
The path $ixv$ lies on a six-cycle
$xiytzvx$ with $d(t)=2$, by
Lemma~\ref{lem:bipartite-angle}.
Since no two degree-two vertices are
adjacent, $z$ is a branch vertex.
Applying Lemma~\ref{lem:bipartite-angle}
at $y$ to {its degree-two neighbors $i,t$}
forces a two-thread $xsz$ with $d(s)=2$.
Hence $s\ne v$.
As illustrated in
Figure~\ref{fig:bipartite-angles}(b),
the paths $xsz$ and $xvz$ form
the four-cycle $xvzsx$, a contradiction.

Hence no core vertex is incident with
both a length-one and a length-two edge.
Since $H$ is connected, either all
core edges have length one or all
have length two.
If all have length one, $G$ has
minimum degree at least three, contradicting Lemma~\ref{lem:bipartite-angle}, which provides a vertex of degree two.
If all have length two, bipartiteness
places all branch vertices in one part
and all {degree two} vertices in the other.
A {$P_3$} centered at a {degree two} vertex
has its opposite vertex in the branch
part, {contradicting Lemma~\ref{lem:bipartite-angle}, which provides a vertex of degree two.}
Therefore $G$ is a cycle, necessarily
$C_6$.
\end{proof}

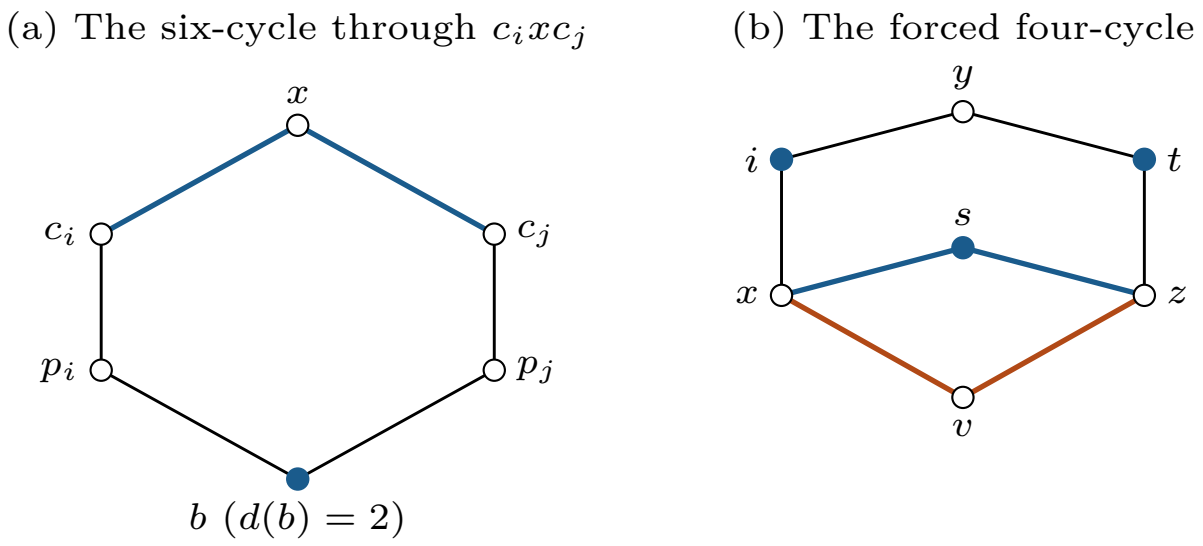
\begin{figure}[tbp]
\centering
\begin{minipage}{.70\linewidth}
\centering
\begin{tikzpicture}[
    x=1cm,y=.9cm,
    every node/.style={font=\scriptsize},
    orangeedge/.style={
        veedge,
        draw=veorange,
        line width=1pt
    }
]


\coordinate (ax) at (1.3,1.8);
\coordinate (aci) at (0,1);
\coordinate (acj) at (2.6,1);
\coordinate (api) at (0,0);
\coordinate (apj) at (2.6,0);
\coordinate (ab) at (1.3,-.8);

\draw[vejoin] (aci)--(ax)--(acj);
\draw[veedge] (aci)--(api)--(ab)--(apj)--(acj);

\node[vevertex] at (ax) {};
\node[vevertex] at (aci) {};
\node[vevertex] at (acj) {};
\node[vevertex] at (api) {};
\node[vevertex] at (apj) {};
\node[veguard] at (ab) {};

\node[velabel,above=3pt] at (ax) {$x$};
\node[velabel,left=3pt] at (aci) {$c_i$};
\node[velabel,right=3pt] at (acj) {$c_j$};
\node[velabel,left=3pt] at (api) {$p_i$};
\node[velabel,right=3pt] at (apj) {$p_j$};
\node[velabel,below=3pt] at (ab)
    {$b\ (d(b)=2)$};

\node[velabel] at (1.3,2.5)
    {(a) The six-cycle through {$c_ixc_j$}};


\coordinate (bx) at (4.5,.55);
\coordinate (bi) at (4.5,1.55);
\coordinate (by) at (5.7,1.9);
\coordinate (bt) at (6.9,1.55);
\coordinate (bz) at (6.9,.55);
\coordinate (bv) at (5.7,-.2);
\coordinate (bs) at (5.7,.9);

\draw[veedge] (bx)--(bi)--(by)--(bt)--(bz);
\draw[orangeedge] (bx)--(bv)--(bz);
\draw[vejoin] (bx)--(bs)--(bz);

\node[vevertex] at (bx) {};
\node[veguard] at (bi) {};
\node[vevertex] at (by) {};
\node[veguard] at (bt) {};
\node[vevertex] at (bz) {};
\node[vevertex] at (bv) {};
\node[veguard] at (bs) {};

\node[velabel,left=3pt] at (bx) {$x$};
\node[velabel,left=3pt] at (bi) {$i$};
\node[velabel,above=3pt] at (by) {$y$};
\node[velabel,right=3pt] at (bt) {$t$};
\node[velabel,right=3pt] at (bz) {$z$};
\node[velabel,below=3pt] at (bv) {$v$};
\node[velabel,above=3pt] at (bs) {$s$};

\node[velabel] at (5.7,2.5)
    {(b) The forced four-cycle};

\end{tikzpicture}
\end{minipage}

\caption{Local configurations in the bipartite case:
(a) a six-cycle forced by
Lemma~\ref{lem:bipartite-angle};
(b) the four-cycle arising from threads of lengths one and two at the same branch vertex.}
\label{fig:bipartite-angles}
\end{figure}

The characterization above immediately determines the
bipartite girth bounds. In particular, increasing the
minimum degree to three excludes the unique girth-six
graph and forces the presence of a four-cycle.

\begin{corollary}\label{thm:bipartite}
Every connected bipartite well-ve-covered graph $G$ with
$\delta(G)\ge2$ has $g(G)\le6$, with equality exactly for $C_6$.
If $\delta(G)\ge3$, then $g(G)=4$.
\end{corollary}

\medskip

We conclude this part by exhibiting families that attain
the girth-four bound. These examples are well-ve-dominated
and hence also well-ve-covered. Besides establishing
sharpness for arbitrarily large minimum degree, they
illustrate the range of possible cardinalities of
minimal ve-dominating sets.

First consider the complete bipartite graphs
$K_{p,q}$ ($p,q\ge3$), with
$\gamma_{ve}=1$, and the crown graphs
$\operatorname{Cr}_k=K_{k,k}-M$ ($k\ge4$),
where $M$ is a perfect matching, with
$\gamma_{ve}=2$.
In $K_{p,q}$ every vertex alone covers all edges.
In a crown, no singleton suffices, whereas every pair in the same
part covers all edges. Every set of at least three vertices contains
such a pair, so all minimal ve-dominating sets have size two.

The preceding families have small common cardinality.
Our next construction shows that this parameter can be
arbitrarily large even when the minimum degree is fixed
at three.

\begin{proposition}
\label{prop:bipartite-R-family}
For $r\ge2$, let $R_r$ be obtained from $r$ disjoint copies
$C_i=K_{3,3}$, with bipartitions $(A_i,B_i)$, by choosing
$a_i\in A_i$, $b_i\in B_i$ and adding every edge $a_ib_j$ with
$i\ne j$. Then $R_r$ is connected, bipartite and well-ve-dominated,
with $\delta(R_r)=3$, $g(R_r)=4$, and every minimal ve-dominating
set has size $r$.
\end{proposition}

{
\begin{proof}
Write $V_i=A_i\cup B_i$, $X_i=A_i\setminus\{a_i\}$ and
$Y_i=B_i\setminus\{b_i\}$, and call the added edges $a_sb_t$ ($s\ne t$)
\emph{cross edges}; see Figure~\ref{fig:bipartite-sharpness}(c). Clearly, $R_r$ is connected and bipartite; it contains
four-cycles, and its vertices of minimum degree are those of $X_i\cup Y_i$,
which have degree three. We use two facts.
\begin{enumerate}
\item[(a)] If $uv$ is an edge of $C_i$, then $N[u]\cup N[v]\supseteq V_i$, with
equality when $u\in X_i$ and $v\in Y_i$. Thus every vertex of $V_i$
ve-dominates every edge of $C_i$, and an edge between $X_i$ and $Y_i$ is
ve-dominated only by vertices of $V_i$.
\item[(b)] For a cross edge $a_sb_t$,
$N[a_s]\cup N[b_t]=\{a_1,\dots,a_r\}\cup\{b_1,\dots,b_r\}\cup Y_s\cup X_t$.
\end{enumerate}
Let $D$ be a minimal ve-dominating set. By (a), $D\cap V_i\ne\emptyset$ for
every $i$, so it suffices to show $|D\cap V_i|\le1$ for every $i$.
Suppose $|D\cap V_i|\ge2$. By (a), every edge of $C_i$ is ve-dominated by at
least two vertices of $D$, and every edge of $C_j$, $j\ne i$, is ve-dominated
by a vertex of $D\cap V_j$. Hence every vertex of $D\cap V_i$ has a private
edge that is a cross edge.
By (b), $a_i$ and $b_i$ ve-dominate all cross edges, so $a_i,b_i\notin D$:
otherwise another vertex of $D\cap V_i$ would have no private edge. Again by
(b), all vertices of $X_i$ ve-dominate the same cross edges, namely the edges
$a_sb_i$ with $s\ne i$; hence $|D\cap X_i|\le1$, and similarly
$|D\cap Y_i|\le1$. Therefore $D\cap V_i=\{x,y\}$ with $x\in X_i$ and
$y\in Y_i$, the private edge of $x$ is $a_jb_i$ for some $j\ne i$, and the
private edge of $y$ is $a_ib_k$ for some $k\ne i$.
By (b) and the definition of a private edge, $D$ contains none of the vertices
$a_1,\dots,a_r,b_1,\dots,b_r$, and $D\cap Y_j=\emptyset=D\cap X_k$.
Thus $\emptyset\ne D\cap V_j\subseteq X_j$ and
$\emptyset\ne D\cap V_k\subseteq Y_k$; in particular $j\ne k$, so $a_jb_k$ is
a cross edge. By (b), it is ve-dominated only by vertices of
$\{a_1,\dots,a_r,b_1,\dots,b_r\}\cup Y_j\cup X_k$, none of which lies in $D$,
a contradiction. Hence $|D\cap V_i|=1$ for every $i$ and $|D|=r$.
\end{proof}}

\noindent
Consequently, the common cardinality of minimal ve-dominating
sets is unbounded even at minimum degree exactly three.
Figure~\ref{fig:bipartite-sharpness} illustrates the three
families, with selected vertices and their {private edges}.

\begin{figure}[htbp]
\centering
\begin{minipage}{.92\linewidth}
\centering

\begin{minipage}[b]{.20\linewidth}
\centering
\begin{tikzpicture}[x=.76cm,y=.70cm]
\path[use as bounding box] (-1.1,-1.3) rectangle (1.1,1.3);

\foreach \i in {0,1,2}{
  \coordinate (a\i) at (-.85,{.95-.95*\i});
  \coordinate (b\i) at (.85,{.95-.95*\i});
}
\foreach \i in {0,1,2}
  \foreach \j in {0,1,2}
    \draw[veedge] (a\i)--(b\j);

\draw[veprivate] (a1)--(b1);

\foreach \i in {0,1,2}{
  \node[vevertex] at (a\i) {};
  \node[vevertex] at (b\i) {};
}
\node[veselected] at (a1) {};
\end{tikzpicture}

\par\smallskip
\small (a) $K_{3,3}$\par $|D|=1$
\end{minipage}
\hfill
\begin{minipage}[b]{.22\linewidth}
\centering
\begin{tikzpicture}[x=.76cm,y=.70cm]
\path[use as bounding box] (-1.2,-1.3) rectangle (1.2,1.3);

\foreach \i/\x/\y in {
  0/-1/1,
  1/1/1,
  2/1/-1,
  3/-1/-1
}{
  \coordinate (o\i) at (\x,\y);
  \coordinate (n\i) at ({.43*\x},{.43*\y});
}

\foreach \i [
  evaluate=\i as \j using {int(mod(\i+1,4))}
] in {0,...,3}{
  \draw[veedge] (o\i)--(o\j);
  \draw[veedge] (n\i)--(n\j);
  \draw[veedge] (o\i)--(n\i);
}

\foreach \i in {0,2}
  \draw[veprivate] (o\i)--(n\i);

\foreach \i in {0,...,3}{
  \node[vevertex] at (o\i) {};
  \node[vevertex] at (n\i) {};
}
\foreach \i in {0,2}
  \node[veselected] at (o\i) {};
\end{tikzpicture}

\par\smallskip
\small (b) $\operatorname{Cr}_4$\par $|D|=2$
\end{minipage}
\hfill
\begin{minipage}[b]{.54\linewidth}
\centering
\begin{tikzpicture}[x=.74cm,y=.70cm]

\foreach \c/\offset in {1/0,2/2.9,3/5.8}{
  \path[
    draw=black!25,
    fill=black!3,
    rounded corners=3pt,
    line width=.35pt
  ]
  ({\offset-.23},-1.16)
  rectangle
  ({\offset+1.43},1.16);

  \foreach \j in {0,1,2}{
    \coordinate (a\c\j)
      at (\offset,{.85-.85*\j});
    \coordinate (b\c\j)
      at ({\offset+1.2},{.85-.85*\j});
  }

  \foreach \j in {0,1,2}
    \foreach \k in {0,1,2}
      \draw[veedge] (a\c\j)--(b\c\k);

  \draw[veprivate] (a\c1)--(b\c1);

  \node[velabel]
    at ({\offset+.6},-1.55)
    {$C_{\c}\cong K_{3,3}$};
}

\draw[vejoin] (b10)--(a20);
\draw[vejoin] (b20)--(a30);
\draw[vejoin]
  (a10) .. controls (.9,2.0) and (3.2,2.0) .. (b20);
\draw[vejoin]
  (a20) .. controls (3.8,2.0) and (6.1,2.0) .. (b30);
\draw[vejoin]
  (a30) .. controls (5.0,2.7) and (2.0,2.7) .. (b10);
\draw[vejoin]
  (a10) .. controls (.3,3.6) and (6.7,3.6) .. (b30);

\foreach \c in {1,2,3}{
  \foreach \j in {0,1,2}{
    \node[vevertex] at (a\c\j) {};
    \node[vevertex] at (b\c\j) {};
  }
  \node[veselected] at (a\c0) {};
}

\node[velabel,above left=1pt]  at (a10) {$a_1$};
\node[velabel,above left=1pt]  at (b10) {$b_1$};
\node[velabel,above left=1pt]  at (a20) {$a_2$};
\node[velabel,above right=1pt] at (b20) {$b_2$};
\node[velabel,above right=1pt] at (a30) {$a_3$};
\node[velabel,above right=1pt] at (b30) {$b_3$};
\end{tikzpicture}

\par\smallskip
\small (c) $R_3$\par $|D|=3$
\end{minipage}

\end{minipage}

\caption{Sharpness examples for the bipartite girth-four
bound: $K_{3,3}$, $\operatorname{Cr}_4$, and $R_3$.
Orange vertices indicate selected vertices, green edges
are private edges, and blue edges in $R_3$ represent
the added edges $a_ib_j$, $i\ne j$, between the three copies of $K_{3,3}$.}
\label{fig:bipartite-sharpness}
\end{figure}
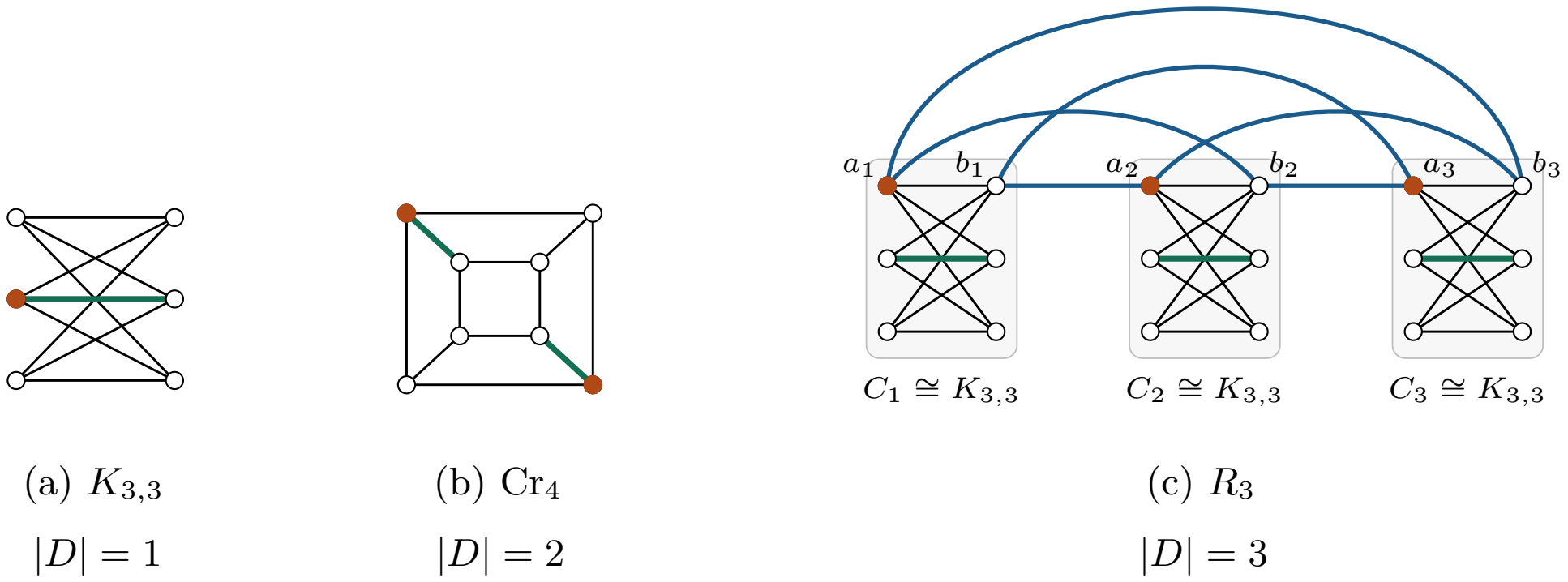

\section{The characterization of girth nine}
\label{sec:equality-nine}

We now characterize the graphs attaining the girth bound
of Theorem~\ref{thm:girth}. The proof combines the
distance-layer structure developed earlier with the
efficient domination properties established in
Section~\ref{sec:main}. { We first record the edges between the fourth-layer vertices below two
neighbors of the root in an auxiliary graph, and derive a criterion for the
existence of an independent set containing one child of each third-layer
vertex.}
We then use local exchanges to show that
two degree-two centers on a nine-cycle force the entire
graph to be that cycle.

Fix a root $r$ and distinct vertices $b,c\in N(r)$
in a graph with $\delta(G)\ge2$ and $g(G)\ge9$.
Let
\(
F_r(b,c)=G[Y_b\cup Y_c].
\)
Define $Q_r(b,c)$ on $X_b\cup X_c$, including isolated
vertices, by projecting each edge of $F_r(b,c)$ onto
its third-layer parents, as illustrated in
Figure~\ref{fig:parent-projection}.

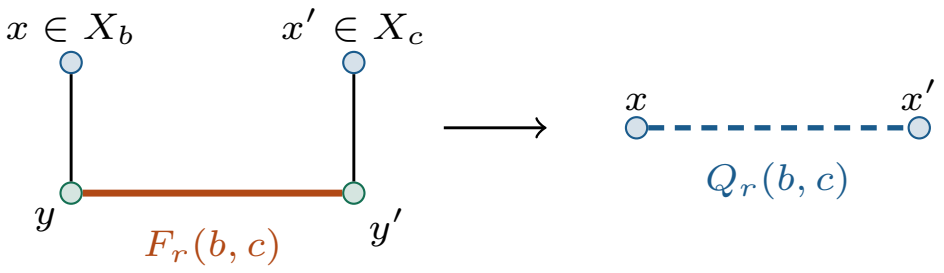
\begin{figure}[htbp]
\centering
\begin{tikzpicture}[
    x=.85cm,y=.72cm,
    parent/.style={vevertex,draw=veblue,fill=veblue!18},
    child/.style={vevertex,draw=vegreen,fill=vegreen!18}
]
\node[parent,label={[velabel]above:$x\in X_b$}] (x) at (0,1.2) {};
\node[parent,label={[velabel]above:$x'\in X_c$}] (xp) at (2.2,1.2) {};
\node[child,label={[velabel]below left:$y$}] (y) at (0,0) {};
\node[child,label={[velabel]below right:$y'$}] (yp) at (2.2,0) {};
\draw[veedge] (x)--(y) (xp)--(yp);
\draw[draw=veorange,line width=1.3pt]
    (y)--node[midway,below=5pt,velabel,text=veorange]
    {$F_r(b,c)$}(yp);
\draw[->,veedge] (2.9,.6)--(3.7,.6);
\node[parent,label={[velabel]above:$x$}] (qx) at (4.4,.6) {};
\node[parent,label={[velabel]above:$x'$}] (qxp) at (6.6,.6) {};
\draw[vejoin,densely dashed]
    (qx)--node[midway,below=5pt,velabel,text=veblue]
    {$Q_r(b,c)$}(qxp);
\end{tikzpicture}
\caption{An edge $yy'\in E(F_r(b,c))$ projects to
the auxiliary edge $xx'\in E(Q_r(b,c))$.}
\label{fig:parent-projection}
\end{figure}

\begin{lemma}
\label{lem:parent-geometry}
The graph $F_r(b,c)$ is a matching. Its projection
induces a bijection between $E(F_r(b,c))$ and the
edges of the simple bipartite graph $Q_r(b,c)$.
\end{lemma}

\begin{proof}
Since $g(G)\ge9$, the graph $G[B_3]$ is a tree.
Two third-layer parents of a vertex in $L_4$ would
create a cycle of length at most eight.
Thus every fourth-layer vertex has a unique parent,
and $Y_b,Y_c$ are disjoint.
An edge within either set would create a cycle
of length at most seven, so both sets are independent.
If $y\in Y_b$ had two neighbors in $Y_c$, their path
within the $c$-branch, of length at most six,
together with the two edges through $y$ would
give a cycle of length at most eight.
Hence $F_r(b,c)$ is a matching.
Finally, {two edges of $F_r(b,c)$ whose ends have the same pair of parents} would create a six-cycle, proving the bijection.
\end{proof}

{Let $W\subseteq X_b\cup X_c$, let $Y_W$ be the set of children of the vertices
of $W$, and let $F_W=F_r(b,c)[Y_W]$. Let $Q_W$ be the graph on $W$ in which
$x,x'$ are adjacent if and only if some child of $x$ is adjacent to some child
of $x'$. By Lemma~\ref{lem:parent-geometry}, $F_W$ is a matching and each edge
$\varepsilon=xx'$ of $Q_W$ arises from exactly one edge of $F_W$; we write
$c(x,\varepsilon)$ for the end of that edge which is a child of $x$.
A vertex $x\in W$ is \emph{free} if it has a child that is isolated in $F_W$.
A \emph{child transversal} of $W$ is a set consisting of exactly one child
$y_x$ of each $x\in W$.

\begin{lemma}\label{lem:parent-selection}
There is an independent child transversal of $W$ if and only if every
component of $Q_W$ contains a cycle or a free vertex.
\end{lemma}

\begin{proof}
Let $\{y_x:x\in W\}$ be an independent child transversal and let $K$ be a
component of $Q_W$ without free vertices. For $x\in V(K)$ the child $y_x$ is
not isolated in $F_W$, so it is an end of exactly one edge of $F_W$; let
$\varphi(x)$ be the corresponding edge of $K$, which is incident with $x$.
If $\varphi(x)=\varphi(x')$ for distinct $x,x'$, then $y_x$ and $y_{x'}$ are
the two ends of the same edge of $F_W$, contradicting independence. Hence
$\varphi$ is injective, $|E(K)|\ge|V(K)|$, and $K$ contains a cycle.

Conversely, we choose for each component $K$ of $Q_W$ distinct edges
$\varepsilon_x$ of $K$, with $\varepsilon_x$ incident with $x$, for all
vertices $x$ of $K$ except possibly one free vertex. If $K$ contains a free
vertex $x_0$, let $U$ be a spanning tree of $K$, and for $x\ne x_0$ let
$\varepsilon_x$ be the first edge of the path in $U$ from $x$ to $x_0$.
Otherwise $K$ contains a cycle; let $U$ be a connected spanning subgraph of
$K$ with exactly one cycle $C$, fix a cyclic orientation of $C$, let
$\varepsilon_x$ be the edge of $C$ leaving $x$ if $x\in V(C)$, and the first
edge of the shortest path in $U$ from $x$ to $C$ otherwise. In both cases the
edges $\varepsilon_x$ are distinct. Now let $y_x=c(x,\varepsilon_x)$, and let
$y_{x_0}$ be a child of $x_0$ isolated in $F_W$ for each exceptional vertex
$x_0$. If $y_xy_{x'}\in E(G)$ for distinct $x,x'\in W$, then this is an edge
of the matching $F_W$, neither end is isolated in $F_W$, and so it is the edge
of $F_W$ giving rise to both $\varepsilon_x$ and $\varepsilon_{x'}$; thus
$\varepsilon_x=\varepsilon_{x'}$, a contradiction.
Hence $\{y_x:x\in W\}$ is an independent child transversal.
\end{proof}}

We next establish a complementary structural result:
in a graph of girth nine, the presence of two degree-two
centers on a nine-cycle forces the entire graph to be
that cycle.

\begin{lemma}
\label{lem:wvc-two-low-centers}
Let $G$ be connected and well-ve-covered, with
$\delta(G)\ge2$ and $g(G)=9$, and let $D$ be an efficient dominating set of $G$.
If $daxepqfybd$ is a nine-cycle with
$d,e,f\in D$ and $d_G(d)=d_G(e)=2$,
then $G\cong C_9$.
\end{lemma}

\begin{proof}
{For $h\in D$, let $C_h=N(h)$ be its block; we use Lemma~\ref{lem:blocks}
throughout. By Corollary~\ref{cor:wvc-domination}, every minimal independent
ve-dominating set of $G$ has cardinality $\gamma(G)=|D|$.
If $D'$ is any efficient dominating set of $G$, then the sets $N[h]$,
$h\in D'$, partition $V(G)$, so $\sum_{h\in D'}(d_G(h)+1)=|V(G)|$, and
$|D'|=|D|$. Comparing with the same identity for $D$ gives
\begin{equation}\label{eq:degree-sum}
\sum_{h\in D\setminus D'}d_G(h)=\sum_{h\in D'\setminus D}d_G(h).
\end{equation}

First suppose $d_G(f)=2$. Let
\(
D_1=(D\setminus\{d,e,f\})\cup\{a,p,y\}
\) and \(
D_2=(D\setminus\{d,e,f\})\cup\{x,q,b\}.
\)
Each of these sets is independent, because the nine-cycle has no chord and
the only neighbors in $D$ of its vertices are $d,e,f$. Each is dominating,
because $\{a,p,y\}$ and $\{x,q,b\}$ both dominate all nine vertices of the
cycle, and $N[d]\cup N[e]\cup N[f]$ consists of these nine vertices.
Since $|D_1|=|D_2|=\gamma(G)$, both sets are efficient dominating sets by
Lemma~\ref{lem:wvc-efficient-domination}. By \eqref{eq:degree-sum},
\[
d_G(a)+d_G(p)+d_G(y)=d_G(x)+d_G(q)+d_G(b)=d_G(d)+d_G(e)+d_G(f)=6 .
\]
As $\delta(G)\ge2$, each of $a,p,y,x,q,b$ has degree two. Hence all nine
vertices of the cycle have degree two in $G$, the cycle is a component of
$G$, and $G\cong C_9$ by connectedness.}

Now suppose $k=d_G(f)\ge3$.
For each $t\in C_f\setminus\{q,y\}$, put
\(
S_t=(D\setminus\{d,e,f\})\cup\{a,b,p,t\}.
\)
Lemma~\ref{lem:blocks} ensures that
$S_t$ is independent and ve-dominating.
The edges $ax,by,ep,ft$ are private for
$a,b,p,t$, respectively.
Figure~\ref{fig:center-exchanges}(a) illustrates
this exchange.

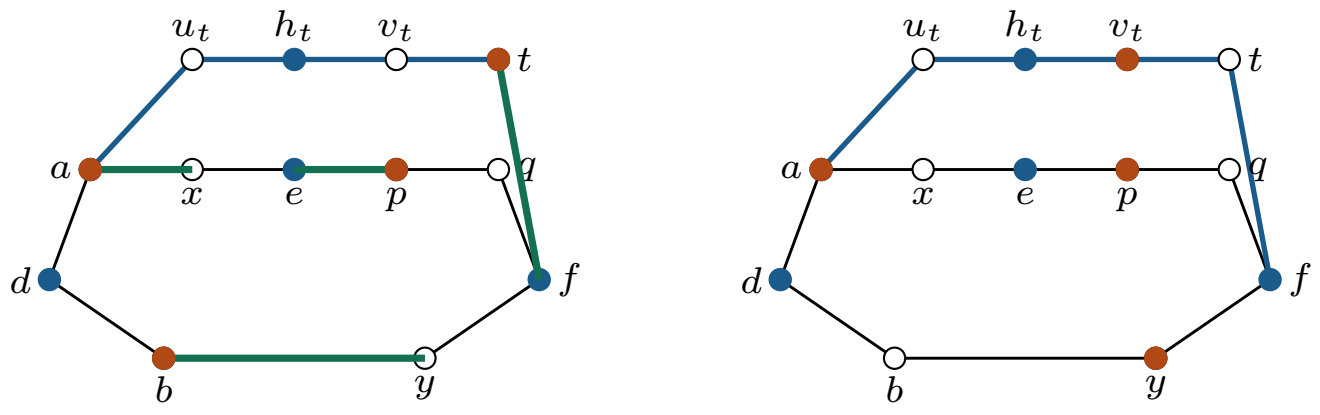
\begin{figure}[htbp]
\centering
\foreach \panel/\captiontext in {
  1/{(a) Local exchange},
  2/{(b) Simultaneous exchange}
}{
\begin{minipage}[t]{4.2cm}
\centering
\begin{tikzpicture}[x=.54cm,y=.52cm]

\coordinate (d) at (-3,0);
\coordinate (a) at (-2.5,1.4);
\coordinate (x) at (-1.25,1.4);
\coordinate (e) at (0,1.4);
\coordinate (p) at (1.25,1.4);
\coordinate (q) at (2.5,1.4);
\coordinate (f) at (3,0);
\coordinate (y) at (1.6,-1);
\coordinate (b) at (-1.6,-1);
\coordinate (u) at (-1.25,2.8);
\coordinate (h) at (0,2.8);
\coordinate (v) at (1.25,2.8);
\coordinate (t) at (2.5,2.8);

\draw[veedge]
  (d)--(a)--(x)--(e)--(p)--(q)--(f)--(y)--(b)--(d);

\draw[vejoin]
  (a)--(u)--(h)--(v)--(t)--(f);

\foreach \vv/\ll/\pp in {
  d/d/left,
  e/e/below,
  f/f/right,
  h/h_t/above
}{
  \node[veguard,label={[velabel]\pp:$\ll$}]
    at (\vv) {};
}

\foreach \vv/\ll/\pp in {
  a/a/left,
  b/b/below,
  p/p/below,
  t/t/right,
  x/x/below,
  q/q/right,
  y/y/below,
  u/u_t/above,
  v/v_t/above
}{
  \node[vevertex,label={[velabel]\pp:$\ll$}]
    at (\vv) {};
}

\ifnum\panel=1
  \draw[veprivate]
    (a)--(x)
    (b)--(y)
    (e)--(p)
    (f)--(t);

  \foreach \vv in {a,b,p,t}{
    \node[veselected] at (\vv) {};
  }
\else
  \foreach \vv in {a,y,p,v}{
    \node[veselected] at (\vv) {};
  }
\fi

\end{tikzpicture}

\par\smallskip
{\small \captiontext}
\end{minipage}
\ifnum\panel=1\hspace{.4cm}\fi
}

\caption{Local and simultaneous exchanges in
Lemma~\ref{lem:wvc-two-low-centers}, illustrated for $k=3$.
Blue vertices are original centers, orange vertices are
selected in the replacement, and green edges indicate
private {edges}. Additional incident edges are omitted.}
\label{fig:center-exchanges}
\end{figure}
{
Let $h\in D\setminus\{d,e,f\}$. Then $h$ has no private edge with respect to
$S_t$ if and only if every vertex of $C_h$ has a neighbor in $\{a,b,p,t\}$;
we then call $h$ \emph{blocked}.
By Lemma~\ref{lem:blocks}, each of $p,t$ has at most one neighbor in $C_h$,
and $a,b$ together have at most one. Furthermore, the following pairs do not
both have a neighbor in $C_h$, because the indicated path, together with a
path of length at most four through $C_h\cup\{h\}$, would form a cycle of
length at most eight: $\{a,p\}$ (path $axep$), $\{b,t\}$ (path $byft$),
$\{p,t\}$ (path $pqft$), and $\{b,p\}$ (path $byfqp$).
Hence at most two vertices of $C_h$ have a neighbor in $\{a,b,p,t\}$, and if
there are two, they are a neighbor of $a$ and a neighbor of $t$.
Since $|C_h|\ge2$, a blocked center $h$ satisfies $C_h=\{u,v\}$ with
$au,vt\in E(G)$. There is at most one blocked center, since two of them,
$h$ and $h'$, would give the eight-cycle $auhvtv'h'u'a$.
If $h$ is blocked, then $S_t\setminus\{h\}$ is still ve-dominating, because
both neighbors of $h$ are dominated by $a$ and $t$. In either case, the
remaining vertices keep their private edges, so we obtain a minimal
independent ve-dominating set of cardinality $\gamma(G)+1$ minus the number of
blocked centers.}
Well-ve-coveredness therefore forces exactly one blocked center $h_t$, with
\(
C_{h_t}=\{u_t,v_t\}, \text{ and }
au_t,v_tt\in E(G).
\)
For convenience, put $h_q=e$, $u_q=x$ and $v_q=p$.
These centers are distinct, since two edges
between the same pair of neighborhood blocks
are impossible.

We now perform a simultaneous exchange.
Replace all centers in
\(
\{d,f\}\cup
\{h_t:t\in C_f\setminus\{y\}\}
\)
by
\(
\{a,y\}\cup
\{v_t:t\in C_f\setminus\{y\}\}.
\)
Figure~\ref{fig:center-exchanges}(b) illustrates
the replacement when $k=3$.
The resulting set $D''$ is independent.
Indeed, an edge between distinct $v_s,v_t$
would close the six-edge path
$v_sh_su_sau_th_tv_t$ to a seven-cycle,
while all other possible contacts are excluded
by Lemma~\ref{lem:blocks}.
The new set dominates every removed block
and has cardinality $\gamma(G)$.
It is therefore efficient by Lemma~\ref{lem:wvc-efficient-domination}.

Since $D''$ is an efficient dominating set, \eqref{eq:degree-sum}
applies. The vertices of $D\setminus D''$ have degrees
$d_G(d)=2$, $d_G(f)=k$ and $d_G(h_t)=2$ for the $k-1$ vertices
$t\in C_f\setminus\{y\}$, with sum $3k$. On the other hand,
$a$ is adjacent to $d$ and to the $k-1$ distinct vertices $u_t$, so
$d_G(a)\ge k$, and $d_G(y)\ge2$, $d_G(v_t)\ge2$. Hence
$\sum_{h\in D''\setminus D}d_G(h)\ge k+2+2(k-1)=3k$, and equality forces
$d_G(a)=k$ and $d_G(y)=d_G(v_t)=2$ for all $t\in C_f\setminus\{y\}$.
The argument so far used only that $daxepqfybd$ is a nine-cycle with
$d,e,f\in D$, $d_G(d)=d_G(e)=2$ and $d_G(f)=k\ge3$. We apply it to two further
nine-cycles of this form. First, in $h_tu_tadbyftv_th_t$ the centers $h_t$ and
$d$ have degree two and the third center is $f$; here $t$ plays the role of
$y$, so $d_G(t)=2$ for every $t\in C_f\setminus\{y\}$.

Second, in $exadbyfqpe$ the centers $e$ and $d$ have degree two and the third
center is $f$; here $x$ plays the role of $a$. For $t\in C_f\setminus\{q,y\}$
we therefore obtain a blocked center of degree two whose neighbors are
adjacent to $x$ and $t$, respectively.
Since $N(t)=\{f,v_t\}$ and $D$ is independent,
its neighbor at $t$ must be $v_t$.
The unique center adjacent to $v_t$ is $h_t$,
whose other neighbor is $u_t$.
Consequently $xu_t\in E(G)$.
Together with $ax,au_t$, this forms a triangle,
contradicting $g(G)=9$.
\end{proof}

We can now complete the equality characterization.
Lemma~\ref{lem:parent-selection} identifies the required
degree-two centers, allowing the preceding lemma to
exclude every graph other than the nine-cycle.

\begin{theorem}
\label{thm:wvc-nine-equality}
Let $G$ be connected and well-ve-covered, with
$\delta(G)\ge2$. Then $g(G)=9$ if and only if
$G\cong C_9$.
\end{theorem}

\begin{proof}
The reverse implication follows from Observation~\ref{obs:cycles}. We therefore assume
that $g(G)=9$.
By Proposition~\ref{pro:domination-bridge}
and Lemmas~\ref{lem:wvc-efficient-domination}
and~\ref{lem:low-center}, $G$ has an efficient dominating set $D$
containing a degree-two center $r$.
For every vertex of $L_3$ outside $D$, its
unique neighbor in $D$ belongs to $L_4$:
no vertex of $D$ lies in $L_1\cup L_2$,
and $G[B_3]$ is a tree.
Thus $P_0=D\cap L_4$ dominates all third-layer vertices outside $D$.
The remaining third-layer vertices belong
to $D$, and none of their fourth-layer
children are adjacent to $P_0$.

{Since $d_G(r)=2$, say $N(r)=\{b,c\}$, we have $L_3=X_b\cup X_c$ and
$G[L_4]=F_r(b,c)$, which is a matching by Lemma~\ref{lem:parent-geometry}.
Let $W=D\cap L_3$ and consider $Q_W$.
If every component of $Q_W$ contained a cycle or a free vertex,
Lemma~\ref{lem:parent-selection} would provide an independent child
transversal of $W$. Together with $P_0$, this would contradict
Lemma~\ref{lem:layer-obstruction}.
Hence $Q_W$ has a tree component without a free vertex.}
This component is nontrivial, since every
parent has a child.
Since the component has no free parent, a leaf $e$
has exactly one fourth-layer child, and hence
$d_G(e)=2$.
{Let $f$ be the neighbor of $e$ in $Q_W$. The edge $ef$ of $Q_W$
arises from an edge $yy'$ of $F_W$, where $y$ is the child of $e$ and $y'$ is
a child of $f$. With the paths from $e$ and $f$ to $r$ it forms a nine-cycle
$r\,b\,z\,e\,y\,y'\,f\,z'\,c\,r$ (with $z,z'\in L_2$, after renaming $b,c$ if
necessary), in which $r,e,f\in D$ and $d_G(r)=d_G(e)=2$.
Lemma~\ref{lem:wvc-two-low-centers} now gives $G\cong C_9$.}
\end{proof}

\section{Concluding Remarks}\label{sec:conclusion}

Our main results show how uniformity among minimal independent
ve-dominating sets constrains girth and determines the two cycle
equality cases, $C_9$ and $C_6$. We close by recording consequences
for well-ve-dominated and proper well-ve-covered graphs, followed
by the remaining sharpness questions.

Since every well-ve-dominated graph is well-ve-covered,
the girth bounds and equality characterizations established
above immediately give the following conclusions.

\begin{corollary}
\label{cor:wvd-bounds}
Let $G$ be a connected well-ve-dominated graph.
\begin{enumerate}
\item If $\delta(G)\ge2$, then $g(G)\le9$,
with equality exactly for $C_9$.
\item If $G$ is bipartite and $\delta(G)\ge2$,
then $g(G)\le6$, with equality exactly for $C_6$.
\item If $\delta(G)\ge3$, then $g(G)\le7$.
\item If $G$ is bipartite and $\delta(G)\ge3$,
then $g(G)=4$, and this bound is sharp for every
prescribed minimum degree at least three.
\end{enumerate}
\end{corollary}

\begin{proof}
Apply Theorems~\ref{thm:girth},
\ref{thm:delta3-girth} and
\ref{thm:wvc-nine-equality}, together with
Corollary~\ref{thm:bipartite}.
The cycles $C_9$ and $C_6$ are well-ve-dominated,
while $K_{k,k}$, $k\ge3$, establishes sharpness
in (4).
\end{proof}

For well-ve-dominated graphs, Corollary~\ref{cor:wvc-domination}
also identifies the domination and isolation numbers.

\begin{corollary}
\label{cor:wvd-domination}
If $G$ is well-ve-dominated, has no isolated vertices,
and $g(G)\ge8$, then
$\gamma(G)=\gamma_{ve}(G)=\iota(G)$.
Moreover, every minimum dominating set is an
efficient dominating set.
\end{corollary}

\begin{proof}
Corollary~\ref{cor:wvc-domination} gives
$\gamma(G)=\iota(G)=\gamma_{ve}(G)$.
Let $D$ be any minimum dominating set.
It is also a minimum ve-dominating set.
Both endpoints of a private edge for $d\in D$
are dominated only by $d$ and lie in the star
$G[N[d]]$.
The edge is therefore incident with $d$.
A neighbor of $d$ in $D$ would cover it too,
so $D$ is independent.
It is therefore a minimal independent
ve-dominating set, and
Lemma~\ref{lem:wvc-efficient-domination}
makes it efficient.
\end{proof}

Properness excludes both cycle equality graphs, giving the
following stronger bounds.

\begin{corollary}
\label{prop:proper-wvc-general}
Let $G$ be a connected proper well-ve-covered graph
with $\delta(G)\ge2$.
Then $g(G)\le8$.
If $\delta(G)\ge3$, then $g(G)\le7$.
If $G$ is bipartite, then $g(G)=4$.
\end{corollary}

\begin{proof}
The general bounds follow from
Theorems~\ref{thm:girth},
\ref{thm:delta3-girth} and
\ref{thm:wvc-nine-equality}.
If $G$ is bipartite and contains no four-cycle,
Theorem~\ref{thm:complete-six} gives $G\cong C_6$,
contrary to properness.
Hence $g(G)=4$.
\end{proof}

The bipartite bound four is sharp, as the following family shows.

\begin{proposition}
\label{prop:proper-chain-family}
For integers $k\ge2$ and $r\ge3$, let $H_{k,r}$
be obtained from disjoint copies $G_i=K_{k,k}$,
with bipartitions $(A_i,B_i)$, by choosing
$a_i\in A_i$, $b_i\in B_i$ and adding the edges
$a_ib_{i+1}$, $1\le i<r$.
Then $H_{k,r}$ is connected, bipartite and
proper well-ve-covered, with
$\delta(H_{k,r})=k$ and $g(H_{k,r})=4$.
Every minimal independent ve-dominating set
of $H_{k,r}$ has size $r$.
\end{proposition}

\begin{proof}
{
Every vertex of $G_i$ ve-dominates every edge of $G_i$, and an edge $u_iv_i$
with $u_i\in A_i\setminus\{a_i\}$, $v_i\in B_i\setminus\{b_i\}$ is ve-dominated
only by vertices of $G_i$; hence every ve-dominating set contains a vertex of
each $G_i$. Any two vertices in the same part of $G_i$ have comparable neighborhoods. If $u,u'$ lie in the same part of $G_i$ and
$N(u)\subseteq N(u')$, then every edge ve-dominated by $u$ has an end in
$N(u)$ and is therefore ve-dominated by $u'$; so a minimal ve-dominating set
does not contain both. As two vertices in different parts of $G_i$ are
adjacent, a minimal independent ve-dominating set contains exactly one vertex
of each $G_i$ and has size $r$. For each $i$ fix $u_i\in A_i\setminus\{a_i\}$ and $v_i\in B_i\setminus\{b_i\}$.}

Fix $1<j<r$ and put
\(
D_j=\{u_i:1\le i\le j\}
\cup\{v_i:j\le i\le r\}.
\)
This set covers every internal edge
and every added bridge.
For $i<j$, the edge $u_iv_i$
is private for $u_i$;
for $i>j$, the edge $u_iv_i$ is private for $v_i$.
The bridges $a_{j-1}b_j$ and $a_jb_{j+1}$
are private for $u_j$ and $v_j$, respectively.
Hence $D_j$ is minimal of size $r+1$,
proving properness.

Connectivity and bipartiteness are immediate.
The vertices other than $a_i,b_i$ have degree $k$, and
the copies $G_i$ contain four-cycles while
the added edges are bridges.
Thus $\delta(H_{k,r})=k$ and $g(H_{k,r})=4$.
\end{proof}

Varying $r$ gives unbounded common cardinality
at fixed minimum degree, while varying $k$
establishes sharpness of the girth-four bound
for every prescribed minimum degree at least two.
Figure~\ref{fig:proper-bipartite-sharpness}
illustrates $H_{2,3}$ together with a minimal
ve-dominating set of size four.

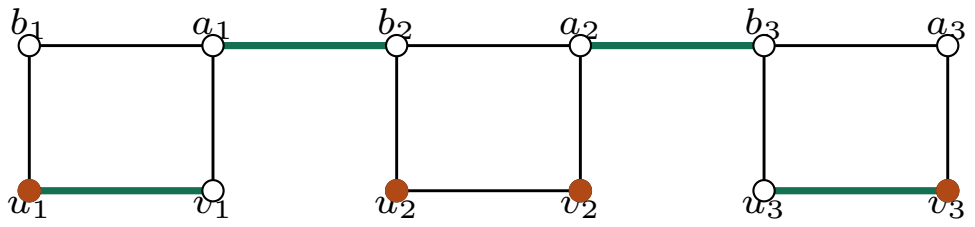
\begin{figure}[htbp]
\centering
\begin{tikzpicture}[x=.90cm,y=.80cm]

\foreach \i/\xx in {1/0,2/2.7,3/5.4} {
  \coordinate (b\i) at (\xx,1.2);
  \coordinate (a\i) at ({\xx+1.35},1.2);
  \coordinate (u\i) at (\xx,0);
  \coordinate (v\i) at ({\xx+1.35},0);

  \draw[veedge]
    (b\i)--(a\i)--(v\i)--(u\i)--(b\i);

  \node[velabel,above] at (b\i) {$b_{\i}$};
  \node[velabel,above] at (a\i) {$a_{\i}$};
  \node[velabel,below] at (u\i) {$u_{\i}$};
  \node[velabel,below] at (v\i) {$v_{\i}$};
}

\draw[veprivate]
  (a1)--(b2)
  (a2)--(b3)
  (u1)--(v1)
  (u3)--(v3);

\foreach \i in {1,2,3} {
  \foreach \vv in {a,b,u,v} {
    \node[vevertex] at (\vv\i) {};
  }
}

\foreach \vv in {u1,u2,v2,v3} {
  \node[veselected] at (\vv) {};
}

\end{tikzpicture}

\caption{The proper well-ve-covered graph $H_{2,3}$.
Orange vertices form a minimal ve-dominating set
$D_2$ of size four, and green edges indicate
its private edges. Every minimal independent
ve-dominating set has size three.}
\label{fig:proper-bipartite-sharpness}
\end{figure}

The sharpness of the general girth bounds remains unresolved
in two cases: girth eight under minimum degree at least two,
and girth seven under minimum degree at least three.
We believe that neither extremal value can be attained
and propose the following two conjectures.

\begin{conjecture}\label{conj:no-girth-eight}
There is no connected well-ve-covered graph $G$ with
$\delta(G)\ge2$ and $g(G)=8$.
\end{conjecture}

\begin{conjecture}\label{conj:no-girth-seven}
There is no connected well-ve-covered graph $G$ with
$\delta(G)\ge3$ and $g(G)=7$.
\end{conjecture}

{If Conjecture~\ref{conj:no-girth-eight} holds, then $C_9$ is the unique
connected well-ve-covered graph with minimum degree at least two and girth
greater than seven, and the bound for proper well-ve-covered graphs drops to
seven. If Conjecture~\ref{conj:no-girth-seven} holds, then the girth bound
under minimum degree at least three improves to six, for well-ve-covered and
well-ve-dominated graphs alike.}

\section*{Acknowledgments}
The authors are deeply grateful to G\"ulnaz Boruzanl\i{} Ekinci for her generous support throughout this work. They warmly thank her for the valuable time she devoted to carefully reading early drafts of the manuscript and for her encouragement and the collegial spirit she brought to our collaboration.

\bibliographystyle{elsarticle-num}
\bibliography{references}
\end{document}